\documentclass{article}
\usepackage{graphicx} 
\usepackage{amsmath, amssymb}
\usepackage{amscd}
\usepackage{verbatim}
\usepackage{tikz-cd}
\usepackage{graphicx} 
\usepackage[english]{babel}
\usepackage{amsthm}
\graphicspath{ {./images/} }

\usepackage[rightcaption]{sidecap}

\usepackage{wrapfig}
\usepackage{blindtext}
\usepackage[linktocpage]{hyperref}
\usepackage{titlesec}

\newtheorem{theorem}{Theorem}[section]
\newtheorem{lemma}[theorem]{Lemma}

\newtheorem{proposition}[theorem]{Proposition}
\newtheorem{definition}[theorem]{Definition}

\newtheorem{conjecture}[theorem]{Conjecture}
\newtheorem{corollary}[theorem]{Corollary}

\title{Quantum determinant, generalized Verma modules 
and the Grassmanian $\mathcal{O}_{q}(Gr(4,2))$}
\author{Arnab Bhattacharjee,
Petr Somberg}
\date{}

\begin{document}

\maketitle

\begingroup
\renewcommand{\thefootnote}{}
\footnotetext{%
\emph{2020 Mathematics Subject Classification.}
Primary: 17B37; Secondary: 20G42.
\newline
\emph{Key words and phrases.}
Quantum determinant, Quantum Grassmannian variety, Quantum Verma modules, Quantum Weyl algebra.
\newline
The first author acknowledges support from HORIZON-MSCA-2021-SE-01-CaLIGOLA.
}
\endgroup

\begin{abstract}
Motivated by the classical constructions in conformal and almost quaternion geometry 
in dimension $4$ related to the $(2,2)$-Grassmanian, we study several aspects of its
quantum analogue.
 In particular, we construct explicit quantum deformation of the determinant polynomial 
associated to the symmetry of the quantum 
Grassmannian ${\mathcal{O}}_q(Gr(4,2))$. The corresponding element 
$\mathcal{O}_{\det}$, known as the quantum determinant, and its powers are realized in terms 
of quantized root vectors and shown to form singular vectors in quantum generalized 
Verma modules of scalar type for $U_q(\mathfrak{sl}_4)$ and its quantum parabolic subalgebra. 
The $q$-dependent families specialize to the determinant of $2\times2$ matrix and its
powers in the classical limit $q \to 1$. The quantum generalized Verma
modules are then realized in a family of quantum Weyl algebras 
$\mathcal{W}^q_{\mathcal{O}_q({Gr}(4,2))}$ on the quantum opposite nilradical, and 
together with the infinite quantum jet operator allow explicit realization of 
associated dualized $q$-family in terms of $U_q(\mathfrak{sl}_4)$-equivariant quantum 
differential operators.
\end{abstract}
\tableofcontents
\section{Introduction}

 The calculus of spinors and twistors in $4$-dimensional Riemannian geometry comprises both
conformal and almost quaternion geometry closely related to the $(2, 2)$-Grassmanians.
Both geometries belong to the category of $|1|$-graded parabolic geometries, \cite{css}. 
The aim of our article is the extension of the construction of a class of invariants to the
quantum (or, $q$-) case, when groups, homogeneous spaces and differential calculi are generalized 
to quantum groups, quantum homogeneous spaces and quantum differential calculi. In particular, we 
devote our attention to the quantum $(2,2)$-Grassmanian and the patterns for equivariant linear 
quantum differential operators acting between quantum homogeneous vector bundles for the quantum
homogeneous Cartan-Klein geometry type models. These invariants correspond to quantum group
generalization of generalized Verma modules homomorphisms studied in 
(cf., \cite{es},\cite{kos},\cite{bgg}).

 The central objects in our article are the quantum groups (\cite{drinfeld1986quantum}, \cite{jimbo1985q}), 
corresponding to the Hopf 
algebra deformations of coordinate algebras of classical series of linear algebraic  
groups or dually Hopf algebra deformations of universal enveloping algebras 
$U(\mathfrak{g})$ of semi-simple Lie algebras $\mathfrak{g}$. The review of their applications 
in low-dimensional topology, integrable systems, categorification, and non-commutative 
geometry, see ~\cite{kassel2012quantum, klimyk2012quantum, lusztig2010introduction}.
The quantum generalized flag manifolds are $q$-analogues of classical generalized
flag manifolds, with the reduced amount of non-commutativity compared to quantum 
groups themselves. The foundational work in this direction, with various aspects
towards nilpotent algebras, cluster structures, representation theory and differential 
calculi, includes \cite{podles1987quantum}, \cite{vaksman1990algebra}, 
\cite{ berenstein2005quantum}, \cite{goodearl2014quantum}, \cite{stokman1999quantized}
and references therein.

 The present work develops general and systematic formalism, which is then applied
to the construction of a $q$-deformation of classical determinant realized as an 
equivariant quantum differential operator acting between quantum 
line bundles over the linear Grassmannian $\mathcal{O}_q(Gr(4,2))$. In more detail, the
homogeneous structure allows to work locally in the quantum jet spaces modeled by 
associated quantum generalized Verma modules and quantum infinite jet operator. It 
turns out that there is quantum analogue of the
classical Weyl algebra, called quantum Weyl algebra, which accommodates quantum generalized 
Verma modules and consequently all our invariants. This structure also allows to build in 
the quantum analogue of the notion of differential operator, so we do not have to rely
on categorical constructions, \cite{lr}.     
We demonstrate all general considerations on the construction of a set of elements 
$\mathcal{O}^n_{\det}$ in $U_q(\mathfrak{n}_{-})$, $n\in{\mathbb N}$, the negative 
nilpotent subalgebra of $U_q(\mathfrak{sl}_4)$ generated by certain subspace of 
quantum root vectors. We show that 
$\mathcal{O}^n_{\det}$ are equivariant for the adjoint action of the quantum parabolic 
subalgebra $U_q(\mathfrak{\mathfrak{p}})$ and, in the classical limit $q \to 1$, specialize to 
the powers of the determinant of $2\times2$ matrix of root vectors in $\mathfrak{sl}_4$. The element 
$\mathcal{O}_{\det}$ and its powers do generate $U_q(\mathfrak{sl}_4)$-module 
homomorphisms between quantum generalized Verma modules, thereby generalizing the classical 
picture (see e.g., \cite{bcw}) to the quantum setting and at the same time revealing new 
connections between geometry and 
representation theory for quantum groups. We remark that being induced from proper parabolics,
the homomorphisms are in the classical case termed non-standard. 

We remark that our quantum Weyl algebras are quantum counterparts of the classical Weyl
algebra modeled on the negative nilradical $\mathfrak{n}_{-}$, and its modules are in the classical terminology
called $D$-modules, \cite{bernstein1975differential}. This perspective parallels with other approaches developing 
quantum analogues of Clifford and Weyl algebras and some (e.g., spinor and oscillator) representations. 
The notion of a quantum infinite jet operator, which extends the construction of the 
classical infinite jet operator, parallels recent formulations of quantum jet bundles 
and non-commutative jet functors \cite{flood2025jet, majid2023quantum}, establishing a geometric 
framework relating quantum generalized Verma module theory to quantum differential operators. 
In addition, our results are intimately related to the structural properties
of the parabolic version of the BGG category ${\fam2 O}_q$ for quantum groups, \cite{am}.

The paper is organized as follows. Section~2 reviews necessary preliminaries on quantum groups and quantum 
generalized flag manifolds, with emphasis on the case of our main interest $\mathcal{O}_q(Gr(4,2))$. 
Section~3 constructs a collection of special elements, termed powers of $q$-deformed determinant, in the 
quantum universal enveloping algebra 
$U_q(\mathfrak{sl}_4)$, and proves their basic properties. They are then used in Section~4, where we
first review and develop basic structural properties of quantum generalized Verma modules and then 
realize our elements as singular vectors detecting composition series of modules in question.
In Section~5 we introduce the notion of quantum Weyl algebra, the $q$-version of classical Weyl algebra,
such that its twisted versions accommodate our quantum generalized Verma modules. In particular, we detail the 
representation theoretical description of the action of quantum universal enveloping algebra $U_q(\mathfrak{sl}_4)$. 
Section~6 constructs the infinite quantum jet operator and studies its invariance. This is then 
used, together with the duality between quantum generalized Verma modules and vector bundle over the
quantum homogeneous space, to convert the result on the composition series on the side of quantum 
generalized Verma module to intertwinning operators which quotient through the infinite quantum jet
operator.  
In the short final section we propose a conjectural generalization to the family $\mathcal{O}_q(Gr(2n,n))$, 
and the general strategy allowing to classify and explicitly compute the composition structure of quantum 
generalized Verma modules. Based on the tools of harmonic analysis, the properties of our operators 
like the local space of its solutions and unitarizability structure can be further investigated. 

In the article we work with complex Lie algebras, so for example use the shorthand 
notation $\mathfrak{sl}_{4}$ instead of $\mathfrak{sl}_{4}(\mathbb{C})$.  
We also assume the deformation parameter $q$ is not equal to 
zero and a root of unity, but some of our results are valid in greater generality.


\section{Preliminaries}


In the present section we collect basic conventions and results used throughout the article,  
in particular some material related to Drinfeld-Jimbo quantum groups $U_{q}(\mathfrak{g})$ 
and associated quantum flag manifolds $\mathcal{O}_{q}(G/P)$, cf. \cite{klimyk2012quantum}.

   Let $\mathfrak{g}$ be a complex simple Lie algebra. The quantized universal enveloping algebra $U_{q}(\frak{g})$ is the unital 
associative algebra generated by 
$E_{i}, F_{i}, K_{i}$ and $K^{-1}_{i}$, $i=1,2, \ldots, rank(\frak{g})$, subject to the relations
\begin{eqnarray}
& K_{i}K^{-1}_{i}= K^{-1}_{i}K_{i}= 1,\, K_{i}E_{j}K^{-1}_{i}= q_{i}^{a_{ij}}E_{j},\, K_{i}F_{j}K^{-1}_{i}= q_{i}^{-a_{ij}}F_{j},
\nonumber \\
& E_{i}F_{j}- F_{j}E_{i}= \delta_{ij} \frac{K_{i}-K^{-1}_{i}}{q_{i}-q_{i}^{-1}},
\nonumber \\
& \sum_{r=0}^{1-a_{ij}}(-1)^{r}\begin{bmatrix}\begin{bmatrix}
1-a_{ij} \\
r
\end{bmatrix}\end{bmatrix}_{q_{i}}E_{i}^{1-a_{ij}-r}E_{j}E^{r}_{i}=0,\,  i\neq j, 
\nonumber \\
& \sum_{r=0}^{1-a_{ij}}(-1)^{r}\begin{bmatrix}\begin{bmatrix}
1-a_{ij} \\
r
\end{bmatrix}\end{bmatrix}_{q_{i}}F_{i}^{1-a_{ij}-r}F_{j}F^{r}_{i}=0,\,  i\neq j,
\end{eqnarray}
where $(a_{ij})$ denotes the Cartan matrix of $\mathfrak{g}$, and $\begin{bmatrix}\begin{bmatrix}
n \\
r
\end{bmatrix}\end{bmatrix}_{q_{i}}:= \frac{[n]_{q_{i}}!}{[r]_{q_{i}}![n-r]_{q_{i}}!}$, $[n]_{q_{i}}:=\frac{q_{i}^{n}- q_{i}^{-n}}{q_{i}-q_{i}^{-1}}$.
There is a bialgebra structure on $U_{q}(\frak{g})$ with coproduct $\Delta$ and 
counit $\epsilon$, uniquely determined by $\Delta(E_{i})= E_{i}\otimes K_{i}+ 1\otimes E_{i}$, 
$\Delta(F_{i})= F_{i}\otimes 1+ K_{i}^{-1}\otimes F_{i}$, $\Delta(K_{i}^{\pm})= K_{i}^{\pm}\otimes K_{i}^{\pm}$, 
$\epsilon(E_{i})= \epsilon(F_{i})=0, \epsilon(K_{i})= 1$. The Hopf algebra structure on 
$U_{q}(\frak{g})$ involves the antipode $S$ fulfilling 
$S(E_{i})= -E_{i}K_{i}^{-1}$, $S(F_{i})= -K_{i}F_{i}$, $S(K_{i})= K_{i}^{-1}$.

Any subset $S$ of simple positive roots in $\mathfrak{g}$ allows to introduce the standard 
quantum parabolic subalgebra $U_q(\frak{p}_S)$ of $U_q(\frak{g})$. The quotient by its nilradical 
$U_q({\frak{p}_S}_{+})$ is called quantum Levi algebra $U_q(\frak{l}_S)$ of $U_q(\frak{p}_S)$. We shall
often omit the set $S$ from the notation. We also use the notation
${\frak n}_-$ for the opposite nilradical, $\frak{g}={\frak n}_-\oplus \frak{p}$, so that 
the Poincare-Birkhoff-Witt theorem claims 
\begin{eqnarray}
U_q(\frak{g})\simeq U_q(\frak{n}_-)\otimes U_q(\frak{p})\simeq U_q(\frak{n}_-)\otimes U_q(\frak{l})\otimes U_q(\frak{p}_+).
\end{eqnarray}
The commutative subalgebra $K_C$ of central elements in $U_q(\mathfrak{l})$ is finitely generated,
and $U_q(\mathfrak{l}_s)$ denotes the semisimple subalgebra of $U_q(\mathfrak{l})$.

Let $V$ be a finite-dimensional type 1 representation of $U_{q}(\frak{g})$ and
$C(V):= \mathrm{span}_{\mathbb{C}}\lbrace c^{V}_{f,v}: v\in V, f\in V^{*}\rbrace \subset U_{q}(\frak{g})^{\circ}$,
	where $U_{q}(\frak{g})^{\circ}$ is the Hopf dual of $U_{q}(\frak{g})$
	and $c^{V}_{f,v}(X):= f(X\triangleright v)$ for all $X\in U_{q}(\frak{g})$.
   Denoting by $G$ the complex Lie group associated to the Lie algebra $\frak{g}$, its 
	quantum coordinate algebra $\mathcal{O}_{q}(G)$ is a subalgebra of $U_{q}(\frak{g})^{\circ}$ 
	generated by $c^{V}_{f, v},\ f\in V^{*}, v\in V$ for all finite-dimensional representations $V$ of $U_{q}(\frak{g})$. 
	In other words, the algebraic Peter–Weyl theorem describes the quantum coordinate ring $\mathcal{O}_{q}(G)$ as
\begin{eqnarray}
\mathcal{O}_{q}(G):= \bigoplus_{\lambda\in P^{+}}C(V(\lambda))
\end{eqnarray}
 with $P^{+}$ denoting the dominant integral weight lattice of $\frak{g}$.
 The quantum homogeneous space associated to a standard parabolic subgroup $P$ of $G$, denoted 
 by $\mathcal{O}_q(G/P)$, is defined as the coideal 
				subalgebra of $\mathcal{O}_{q}(G)$ of invariant elements under 
				the action of $U_{q}(\frak{p})$. In other words,  
				\begin{eqnarray}
				\mathcal{O}_{q}(G/P):= \lbrace u^{i}_{j}\in \mathcal{O}_{q}(G): X\triangleright u^{i}_{j}= \sum_{k=1}^{rank(\frak{g})} u^{i}_{k}\langle X, 
				 u^{k}_{j}\rangle= \epsilon(X)u^{i}_{j}, \forall X\in U_{q}(\frak{p}) \rbrace .
				\end{eqnarray} 
				The previous definition can be discussed in terms of the compact real form $G_{\mathbb R}$
				and its coideal subalgebra given by the intersection of $P$ and $G_{\mathbb R}$.
				
Let \(V\) be a finite-dimensional left
\(U_q(\mathfrak p)\)-module and let $V^*=\operatorname{Hom}(V,\mathbb C)$ be its dual, equipped with right
comodule action of the quantum parabolic subgroup \(\mathcal O_q(P)\) of \(\mathcal O_q(G)\). The quantum homogeneous vector bundle 
is the cotensor product 
$\mathcal O_q(G)\square_{\mathcal O_q(P)}V^*$ given by the subspace of $\mathcal O_q(G)\otimes V^*$ defined as
\begin{gather}
\mathcal O_q(G)\square_{\mathcal O_q(P)}V^*  
:=
\\ \nonumber
\left\{
\sum_i f_i\otimes v_i^*
\in\mathcal O_q(G)\otimes V^*
\;\middle|\;
\sum_i
f_{i(0)}\otimes v_{i(0)}^*
\otimes f_{i(1)}v_{i(1)}^*
=
\sum_i f_i\otimes v_i^*\otimes 1 \right\},
\end{gather}
where the last condition combines the right coaction $\Delta_R$ of ${\fam2 O}_q(P)$ on ${\fam2 O}_q(G)$
and the right coaction $\delta_{V^*}$ of ${\fam2 O}_q(P)$ on $\mathcal O_q(G)\square_{\mathcal O_q(P)}V^*$.			

        Let $\lambda \in \mathfrak{h}^{*}_{\frak{g}}$, where $\mathfrak{h}_{\frak{g}}$ denotes the Cartan subalgebra of 
				$\mathfrak{g}$. Then the quantum generalized Verma module $M(\lambda)$ associated to the pair $\frak{g}$ 
				and its quantum parabolic subalgebra $U_{q}(\frak{p})$ such that $\mathbb{C}_{\lambda}$ is
				a character representation of the quantum Levi subalgebra given by 
				$\lambda \in \mathfrak{h}^{*}_{\frak{g}}$, is  
    \[
        M(\lambda) := U_{q}(\mathfrak{g}) \otimes_{U_{q}(\mathfrak{p})} \mathbb{C}_{\lambda}.
    \]
    In general, for a $U_{q}(\mathfrak{p})$-module $V$, the quantum generalized Verma module $M(V)$ for 
		the pair $U_{q}(\mathfrak{g})$, ${U_{q}(\mathfrak{p})}$ and ${U_{q}(\mathfrak{p})}$-module 
		$V$ is defined as the quotient
    \begin{eqnarray}
        M(V) := U_{q}(\mathfrak{g}) \otimes_{U_{q}(\mathfrak{p})} V
              = \bigl(U_{q}(\mathfrak{g}) \otimes V\bigr)/I(\mathfrak{g},V),
    \end{eqnarray}
    by the left $U_{q}(\mathfrak{g})$-ideal $I(\mathfrak{g},V)$,
    \[
        I(\mathfrak{g},V) := \langle X \otimes v - 1 \otimes X \triangleright v : X \in U_{q}(\mathfrak{p}),\ v \in V \rangle .
    \]
The duality pairing between $M(V)$ and $\mathcal{O}_{q}(G/P,V^*)$ is
discussed in Section \ref{dualitypairing}. The other representation 
theoretical properties of quantum generalized Verma modules, like their
central (infinitesimal) character, can be found in the bibliography
(e.g., \cite{klimyk2012quantum}.) 


\subsection{Quantum Grassmannian variety $Gr(4,2)$}
 
We detail the general description given in previous 
paragraphs for the case of our main interest, namely ${\mathfrak g}=U_{q}(\mathfrak{sl}_{4})$ 
and associated quantum flag manifold $\mathcal{O}_{q}(Gr(4,2))$ .
The quantized universal enveloping algebra $U_{q}(\frak{sl}_{4})$ is the unital 
associative algebra generated by $E_{i}, F_{i}, K_{i}$ and $K^{-1}_{i}$, $i=1,2,3$, 
subject to the relations
\begin{eqnarray}
& K_{i}K^{-1}_{i}= K^{-1}_{i}K_{i}= 1, \,
K_{i}E_{j}K^{-1}_{i}= q^{a_{ij}}E_{j},\, K_{i}F_{j}K^{-1}_{i}= q^{-a_{ij}}F_{j},\nonumber \\
& E_{i}F_{j}- F_{j}E_{i}= \delta_{ij} \frac{K_{i}-K^{-1}_{i}}{q-q^{-1}}, \nonumber \\ \nonumber
& \sum_{r=0}^{1-a_{ij}}(-1)^{r}\begin{bmatrix}\begin{bmatrix}
1-a_{ij} \\
r
\end{bmatrix}\end{bmatrix}_{q}E_{i}^{1-a_{ij}-r}E_{j}E^{r}_{i}=0,\,\,\,\,\,\,\,\,\,\,  i\neq j,
\\
& \sum_{r=0}^{1-a_{ij}}(-1)^{r}\begin{bmatrix}\begin{bmatrix}
1-a_{ij} \nonumber \\
r
\end{bmatrix}\end{bmatrix}_{q}F_{i}^{1-a_{ij}-r}F_{j}F^{r}_{i}=0,\,\,\,\,\,\,\,\,\,\,  i\neq j,
\end{eqnarray}\label{quantumrelations}
where $(a_{ij})$ denotes the Cartan matrix of the Lie algebra $\mathfrak{sl}_{4}$.
 As for the quantum subalgebras of $U_{q}(\frak{sl}_{4})$, we consider the Hopf subalgebra 
$$U_{q}(\frak{l}):= \mathbb{C}\langle E_{i}, F_{i}, K_{j}^{\pm1}: i=1,3,\ j=1,2,3\rangle$$ 
called the quantum Levi subalgebra of $U_{q}(\frak{sl}_{4})$, and the Hopf subalgebra
$$U_{q}(\frak{p}):= \mathbb{C}\langle E_{j}, F_{i}, K_{j}^{\pm1}: i=1,3,\ j=1,2,3\rangle$$
termed quantum parabolic subalgebra of $U_{q}(\frak{sl}_{4})$. Clearly, the
quantum Levi algebra $U_{q}(\frak{l})$ is a Hopf subalgebra of the 
quantum parabolic subalgebra $U_{q}(\frak{p})$. 

 
   The dual pairing between $U_{q}(\mathfrak{sl}_{4})$ and 
	$\mathcal{O}_{q}(SL_{4})$
\begin{eqnarray}\label{sl4dualpairing} \nonumber
\langle \cdot , \cdot \rangle: U_q(\mathfrak{sl}_4) \times \mathcal{O}_q(SL_4) \longrightarrow \mathbb{C},
\end{eqnarray}
is given, for $1\leq i,j \leq 3$, by
\begin{eqnarray}
\langle K_{i}^{-1}, u^{i}_{i}\rangle = \langle K_{i}, u^{i+1}_{i+1}\rangle = q,\,
\langle K_{i}, u^{j}_{j}\rangle
= 1\, (j\neq i,i+1), \, \nonumber
\langle E_{i}, u^{i+1}_{i}\rangle
= \langle F_{i}, u^{i}_{i+1}\rangle
= 1.
\end{eqnarray}

        The quantum Grassmannian variety of $Gr(4,2)$, denoted by $\mathcal{O}_{q}(Gr(4,2))$, is defined as the coideal 
				subalgebra of $\mathcal{O}_{q}(SL_{4})$ of invariant elements under 
				the action of $U_{q}(\frak{p})$. In other words, 
				it is given by 
				\begin{eqnarray}\nonumber
				\mathcal{O}_{q}(Gr(4,2)):= \lbrace u^{i}_{j}\in \mathcal{O}_{q}(SL_{4}): 
				X\triangleright u^{i}_{j}= \sum_{k=1}^{3} u^{i}_{k}\langle X, 
				 u^{k}_{j}\rangle= \epsilon(X)u^{i}_{j}, \forall X\in U_{q}(\frak{p}) \rbrace
				\end{eqnarray} 
        Given $X,Y \in U_{q}(\frak{sl}_{4})$, the left adjoint action of $U_{q}(\frak{sl}_{4})$ on itself is 
				$ad_{L}(X)(Y):= X_{(1)}YS(X_{(2)})$ and we use for it the shorthand notation $X\triangleright Y$.
        Denoting by $\mathfrak{h}=\mathfrak{h}_{\mathfrak{sl}_4}$ the Cartan subalgebra of $\mathfrak{sl}_{4}$, and
				$\varpi_1,\varpi_2,\varpi_3\in \mathfrak{h}^*$ are the fundamental weights 
				of \(\mathfrak{sl}_4\). We use the convention $(a,b,c)$ for the three-component weights, corresponding
				to the weight representatives \((a,b,c,0)\) in \(\mathfrak{gl}_4\). This means that 
				$(a,b,c)=a\varpi_1+b\varpi_2+c\varpi_3$ with
\begin{eqnarray}\label{weightconvention}
\varpi_1=\frac14(3,-1,-1,-1),
\quad
\varpi_2=\frac14(2,2,-2,-2),
\quad
\varpi_3=\frac14(1,1,1,-3),
\end{eqnarray}
cf. \cite{baston2016penrose}. Given $\lambda, \mu \in \mathfrak{h}^*$, the central characters $\chi_{\lambda}, \chi_{\mu}$ of $\lambda, \mu$, respectively,
are equal $\chi_{\lambda} = \chi_{\mu}$ if and only if $\mu= w\cdot \lambda$ for some Weyl group element $w\in \mathcal{W}_{\mathfrak{sl}_4}$, see
\cite{klimyk2012quantum}, Theorem $46$.  

We denote by $\mathfrak{n}_{-}$ the opposite nilradical of $\mathfrak{p}_+$ in $\mathfrak{sl}_{4}$,
so that its quantized universal enveloping algebra ${U_{q}(\mathfrak{n}_{-})}$ is the algebra of quantum 
$2\times 2$ matrices. This is a special case of the algebra $\mathbb{C}_{q}[M_{d\times k}]$ of quantum 
$d\times k$ matrices associated to the negative nilradical of the quantum linear Grasmanian $\mathcal{O}_{q}(Gr(k+d,k))$, 
cf. \cite{berenstein2008braided}.
This $\mathbb{Q}(q)$-algebra is generated by $x_{ij},\ 1\leq i\leq d,\ 1\leq j\leq k$, fulfilling the 
following defining set of relations for $1\leq i<i^{'}\leq d,\ 1\leq j<j^{'}\leq k$:
\begin{eqnarray}\label{def:quantummatrixalgebra}
& x_{i^{'}j}x_{ij}= qx_{ij}x_{i^{'}j},\, x_{ij^{'}}x_{ij}= qx_{ij}x_{ij^{'}},\, x_{i^{'}j^{'}}x_{i^{'}j}= qx_{i^{'}j}x_{i^{'}j^{'}}, 
\nonumber \\
& x_{i^{'}j^{'}}x_{ij^{'}}= qx_{ij^{'}}x_{i^{'}j^{'}},\,\,\,\,\, x_{i^{'}j}x_{ij^{'}}= x_{ij^{'}}x_{i^{'}j}, 
\nonumber \\
& x_{i^{'}j^{'}}x_{ij}- x_{ij}x_{i^{'}j^{'}}= (q-q^{-1})x_{ij^{'}}x_{i^{'}j} .
\end{eqnarray}				


\section{Quantum determinant} 

In the classical case $q=1$, the vector space $M_{n\times n}$ of $n\times n$ matrices is a 
$U(\frak{sl}_{n})\times U(\frak{sl}_{n})$-module, where the first and the second component of 
$U(\frak{sl}_{n})\times U(\frak{sl}_{n})$ acts on columns and rows of  $M_{n\times n}$, respectively.
Moreover, according to classical invariant theory for $SL(n, \mathbb{C})$, cf. \cite{goodman2000representations}, the
ring of invariants for combined left and right action of $SL(n, \mathbb{C})$ on 
$n\times n$ matrices over the field $\mathbb{C}$ is generated by the determinant polynomial. 
We construct a $q$-deformation of the determinant on the quantized root vectors of 
the quantized universal enveloping algebra ${U_{q}(\mathfrak{n}_{-})}$ of the negative 
nilradical $\mathfrak{n}_{-}$ associated to a proper parabolic subalgebra ${\frak p}$ of $\frak{sl}_{4}$. 
As we shall prove, this element termed 
quantum determinant as well as its powers do generate non-trivial homomorphisms of quantum 
generalized Verma modules for $U_{q}(\frak{sl}_{4})$. In the case discussed in our
article, the quantized root vectors generating $\mathfrak{n}_{-}$ are 
\begin{eqnarray}\label{quantumrootvectors42}
F_{2},\ [F_{1}, F_{2}]_{q^{-1}},\ [F_{3}, F_{2}]_{q^{-1}},\ [F_{3}, [F_{1}, F_{2}]_{q^{-1}}]_{q^{-1}}.
\end{eqnarray}
We refer to \cite{BS}, \cite{klimyk2012quantum} for the construction of negative nil-radical subalgebra 
associated to the case of $\mathcal{O}_{q}(Gr(4,2))$. 
\begin{lemma}\label{lemma:q-deformed det}
The element $\mathcal{O}_{\det}\in {U_{q}(\mathfrak{n}_{-})}$ defined as
\begin{eqnarray}\label{Odetlincomb}
\mathcal{O}_{\det} &:=& A\, [F_{1},F_{2}]_{q^{-1}}[F_{3}, F_{2}]_{q^{-1}}+ B\, [F_{3}, F_{2}]_{q^{-1}}[F_{1}, F_{2}]_{q^{-1}}
\nonumber \\
& & + C\, F_{2}[F_{3}, [F_{1}, F_{2}]_{q^{-1}}]_{q^{-1}}+ D\, [F_{3}, [F_{1}, F_{2}]_{q^{-1}}]_{q^{-1}}F_{2},
\end{eqnarray}
with $A,B,C,D \in \mathbb{Q}(q)$, is invariant under the action of the semisimple component 
of the quantum Levi subalgebra $U_q(\frak{l_s})$ if and only if
\begin{eqnarray}\label{systemABCD}
qA + C = 0, 
\qquad B + qD = 0, 
\qquad A + qD = 0, 
\qquad C + qB = 0.
\end{eqnarray}
The homogeneous system of linear equations \eqref{systemABCD} has, up to a multiple,
unique solution $(A,B,C,D)=(1,1,-q,-q^{-1})$.
\end{lemma}
\begin{proof}
    The left adjoint action of $U_q(\frak{l})$ on $U_q(\mathfrak{sl}_{4})$ is defined by
\[
X \triangleright Y := \mathrm{ad}_L(X)(Y) = X_{(1)} Y S(X_{(2)}), 
\qquad X \in U_q(\mathfrak{l}), \; Y \in U_q(\mathfrak{sl}_{4}),
\]
 Since $U_q(\mathfrak{sl}_{4})$ is an $U_q(\frak{l})$-module algebra, the invariance 
of $\mathcal{O}_{\mathrm{det}}$ means
\[
X \triangleright \mathcal{O}_{det} = 0 \quad \text{for all } X \in U_q(\frak{l}_s).
\]

It suffices to analyze the action for generators $F_1, F_3, E_1, E_3 \in U_q(\frak{l})$:  
the action of $E_1$ is
\begin{align*}
E_1 \triangleright \big([F_1,F_2]_{q^{-1}} [F_3,F_2]_{q^{-1}}\big) 
&= (E_1 \triangleright [F_1,F_2]_{q^{-1}})(K_1 \triangleright [F_3,F_2]_{q^{-1}}) 
= q F_2 [F_3,F_2]_{q^{-1}}, \\
E_1 \triangleright \big([F_3,F_2]_{q^{-1}} [F_1,F_2]_{q^{-1}}\big) 
&= [F_3,F_2]_{q^{-1}} (E_1 \triangleright [F_1,F_2]_{q^{-1}}) 
= [F_3,F_2]_{q^{-1}} F_2, \\
E_1 \triangleright \big(F_2 [F_3,[F_1,F_2]_{q^{-1}}]_{q^{-1}}\big) 
&= F_2 \,(E_1 \triangleright [F_3,[F_1,F_2]_{q^{-1}}]_{q^{-1}}) 
= F_2 [F_3,F_2]_{q^{-1}}, \\
E_1 \triangleright \big([F_3,[F_1,F_2]_{q^{-1}}]_{q^{-1}} F_2\big) 
&= (E_1 \triangleright [F_3,[F_1,F_2]_{q^{-1}}]_{q^{-1}})(K_1 \triangleright F_2) 
= q [F_3,F_2]_{q^{-1}} F_2,
\end{align*}
and the action of $E_3$ 
\begin{align*}
E_3 \triangleright \big([F_1,F_2]_{q^{-1}} [F_3,F_2]_{q^{-1}}\big) 
&= [F_1,F_2]_{q^{-1}} (E_3 \triangleright [F_3,F_2]_{q^{-1}}) 
= [F_1,F_2]_{q^{-1}} F_2, \\
E_3 \triangleright \big([F_3,F_2]_{q^{-1}} [F_1,F_2]_{q^{-1}}\big) 
&= (E_3 \triangleright [F_3,F_2]_{q^{-1}})(K_3 \triangleright [F_1,F_2]_{q^{-1}}) 
= q F_2 [F_1,F_2]_{q^{-1}}, \\
E_3 \triangleright \big(F_2 [F_3,[F_1,F_2]_{q^{-1}}]_{q^{-1}}\big) 
&= F_2 \,(E_3 \triangleright [F_3,[F_1,F_2]_{q^{-1}}]_{q^{-1}}) 
= F_2 [F_1,F_2]_{q^{-1}}, \\
E_3 \triangleright \big([F_3,[F_1,F_2]_{q^{-1}}]_{q^{-1}} F_2\big) 
&= (E_3 \triangleright [F_3,[F_1,F_2]_{q^{-1}}]_{q^{-1}})(K_3 \triangleright F_2) 
= q [F_1,F_2]_{q^{-1}} F_2.
\end{align*}

The substitution into \eqref{Odetlincomb} then results into the system of 
linear equations \eqref{systemABCD}.
Similarly, it is straightforward to compute the left adjoint action of $F_1$ and
$F_3$, e.g. $F_1$ acts as (the analogous computation for $F_3$ is omitted)

\medskip
\noindent
\begin{align*}
F_1 \triangleright \big([F_1,F_2]_{q^{-1}}[F_3,F_2]_{q^{-1}} \big) 
&= q\,[F_1,F_2]_{q^{-1}} [F_3,[F_1,F_2]_{q^{-1}}]_{q^{-1}}, \\
F_1 \triangleright \big( [F_3,F_2]_{q^{-1}}[F_1,F_2]_{q^{-1}} \big) 
&= \,[F_3,[F_1,F_2]_{q^{-1}}]_{q^{-1}} [F_1,F_2]_{q^{-1}}, \\
F_1 \triangleright \big( F_2 [F_3,[F_1,F_2]_{q^{-1}}]_{q^{-1}} \big) 
&= \,[F_1,F_2]_{q^{-1}} [F_3,[F_1,F_2]_{q^{-1}}]_{q^{-1}}, \\
F_1 \triangleright \big( [F_3,[F_1,F_2]_{q^{-1}}]_{q^{-1}} F_2 \big) 
&= q \,[F_3,[F_1,F_2]_{q^{-1}}]_{q^{-1}} [F_1,F_2]_{q^{-1}}
\end{align*}

and the substitution into \eqref{Odetlincomb} results in \eqref{systemABCD} again.
The invariance of $\mathcal{O}_{\det}$ for $F_1, F_3, E_1$ and $E_3$ implies its invariance 
for the action of $U_q(\frak{l}_s)$. 
\end{proof}
\begin{definition}\label{qdeterminant}
The element $\mathcal{O}_{\det}\in U_q({\frak n}_-)$, defined by 
\begin{eqnarray}\label{quantumdeterminant}
\mathcal{O}_{\det} &=& [F_{1}, F_{2}]_{q^{-1}}[F_{3}, F_{2}]_{q^{-1}} + [F_{3}, F_{2}]_{q^{-1}}[F_{1}, F_{2}]_{q^{-1}} 
\nonumber \\
& & - q\,F_{2}[F_{3},[F_{1}, F_{2}]_{q^{-1}}]_{q^{-1}} 
- q^{-1}[F_{3}, [F_{1}, F_{2}]_{q^{-1}}]_{q^{-1}}F_{2},
\end{eqnarray}
is called the \emph{quantum determinant} associated with ${\frak n}_-$. $\mathcal{O}_{\det}$ can 
be described in terms of the action of symmetric group $S_{2}$ 
on the root vectors \eqref{quantumrootvectors42} generating $U_{q}(\mathfrak{n}_{-})$, 
cf. \cite{klimyk2012quantum}. In particular, introducing the notation  
\[
\theta_{11} = [F_{1}, F_{2}]_{q^{-1}}, 
\quad \theta_{12} = F_{2}, 
\quad \theta_{21} = [F_{3},[F_{1}, F_{2}]_{q^{-1}}]_{q^{-1}}, 
\quad \theta_{22} = [F_{3}, F_{2}]_{q^{-1}},
\]
$\mathcal{O}_{\det}$ admits a compact expression which justifies the terminology:
\[
\mathcal{O}_{\det} 
= \sum_{\rho \in S_{2}} \ \sum_{\sigma \in S_{2}} (-q)^{\operatorname{sgn}(\rho)\, l(\sigma)} 
\,\theta_{\rho(1),\,\sigma(\rho(1))}\,\theta_{\rho(2),\,\sigma(\rho(2))},
\] 
where $l(\sigma)$ denotes the length of the permutation $\sigma$ and 
$\operatorname{sgn}(\rho)$ is the sign of the permutation $\rho$.
\end{definition}
We note that in the classical limit $q \to 1$, the normalized element $\mathcal{O}_{\det}$ 
specializes to the classical determinant on the space of $2\times 2$ square matrices.

In the next Lemma we prove that the element $\mathcal{O}_{\det}$ has
convenient properties for the left adjoint action of other 
generators of quantum parabolic subalgebra $U_{q}(\mathfrak{p})$. We start with
the remaining simple positive root $E_2$:
\begin{lemma}\label{lemma:E2_action} 
In the quantum universal enveloping algebra $U_{q}(\frak{sl}_{4})$ there is an identity   
\begin{eqnarray}
E_{2}\mathcal{O}_{\det} &=& \mathcal{O}_{\det}E_{2} 
+ \, (1+q^{-2})F_{2}F_{1}F_{3}(\frac{-q^{-1}K_{2}+ qK_{2}^{-1}}{q-q^{-1}}) \nonumber \\
& & + (1+q^{-2})F_{1}F_{2}F_{3}(\frac{K_{2}- K_{2}^{-1}}{q-q^{-1}}) 
    +\, q^{-2}F_{3}F_{2}F_{1}(\frac{K_{2}- K_{2}^{-1}}{q-q^{-1}}) \nonumber \\
& &	  + (1+ q^{-2})F_{1}F_{3}F_{2}(\frac{-qK_{2}+ q^{-1}K_{2}^{-1}}{q-q^{-1}}) \label{OdetE2}
\end{eqnarray}
\end{lemma}
\begin{proof}   
We compute the action of $E_2$ on each of the four summands of $\mathcal{O}_{\det}$, 
\eqref{quantumdeterminant}, separately. Repeating the application of the commutation relation
$E_2 F_2 - F_2 E_2 = \frac{K_2 - K_2^{-1}}{q-q^{-1}}$, we get the following 
contributions:
\begin{enumerate}
\item
 The left adjoint action on the first term gives  

$E_2 \triangleright \big([F_1,F_2]_{q^{-1}} [F_3,F_2]_{q^{-1}}\big)
= [F_1,F_2]_{q^{-1}} [F_3,F_2]_{q^{-1}} E_2 
+ \text{"subleading terms"}.$
\item
The left adjoint action on the second term gives  

$E_2 \triangleright \big([F_3,F_2]_{q^{-1}} [F_1,F_2]_{q^{-1}}\big)
= [F_3,F_2]_{q^{-1}} [F_1,F_2]_{q^{-1}} E_2 
+ \text{"subleading terms"}.$
\item
The left adjoint action on the third term gives 

$E_2 \triangleright \big(F_2 [F_3,[F_1,F_2]_{q^{-1}}]_{q^{-1}}\big)
= F_2 [F_3,[F_1,F_2]_{q^{-1}}]_{q^{-1}} E_2 
+ \text{"subleading terms"}.
$
\item
The left adjoint action on the fourth term gives

$E_2 \triangleright \big([F_3,[F_1,F_2]_{q^{-1}}]_{q^{-1}} F_2\big)
= [F_3,[F_1,F_2]_{q^{-1}}]_{q^{-1}} F_2 E_2 
+ \text{"subleading terms"},
$
\end{enumerate}
where "subleading terms" denotes the sum of monomials in simple roots of 
degree less than the leading term. All subleading terms can be combined 
into four families given by monomials
$
F_2F_1F_3, F_1F_2F_3, F_3F_2F_1, F_1F_3F_2
$
(multiplied by the Cartan group generators), and altogether collect into
the expression \eqref{OdetE2}. This completes the proof of the formula.
\end{proof}

We introduce the notation $K_C$ for the set of generators of the algebra of central 
elements in $U_{q}(\frak{l})$. In the case of $\mathcal{O}_{q}(Gr(4,2))$ we 
have $K_C=K_{1}K_{2}^{2}K_{3}$, and for the general case of $A$-series irreducible 
quantum flag manifolds we can refer to \cite{BS}, Lemma $5.1$.  

\begin{lemma}\label{lemma:central element}
    The action of the central element $K_C\in U_{q}(\frak{l})$, 
		$U_{q}(\frak{l})\subset U_{q}(\mathfrak{sl}_{4})$, 
		on $\mathcal{O}_{\det}$ 
		is given by 
		$$
		K_{C}\triangleright \mathcal{O}_{\det}= q^{-4}\mathcal{O}_{\det}.
		$$
\end{lemma}
\begin{proof}
    By structural relations \eqref{quantumrelations}, 
    $$
		K_{C}\triangleright \mathcal{O}_{\det}= K_{1}K_{2}^{2}K_{3}\triangleright \mathcal{O}_{\det}
    = q^{-4}\mathcal{O}_{\det} . \label{KCaction}
		$$
\end{proof}


\section{Quantum generalized Verma modules for $U_{q}(\frak{sl}_{4})$ and their homomorphisms}

In the present section we construct a non-trivial homomorphism between quantum generalized Verma 
modules $M(\lambda)$ and $M(\mu)$ for the pair $U_{q}(\frak{sl}_{4})$ and its quantum
parabolic subalgebra $U_{q}(\frak{p})$ associated with $Gr(4,2)$ in such a way that 
$\mathcal{O}_{\det}\otimes 1_{\mu}$ 
is the singular vector in $M(\mu)$ for specific characters 
$\lambda, \mu$ to be determined.

The left $U_{q}(\frak{sl}_{4})$-module structure of the quantum generalized Verma module 
$M(V)$, induced from a finite-dimensional $U_{q}(\frak{p})$-module $V$, is defined as follows 
(cf., \cite{klimyk2012quantum}): for $a,X\in U_{q}(\frak{sl}_{4}), v\in V$, we have
\begin{eqnarray}
X\triangleright (a\otimes v)= Xa\otimes v\, .
\end{eqnarray}
The next observation holds in complete generality for arbitrary quantum generalized 
Verma module built out of $U_{q}(\frak{g}), 
{U_{q}(\frak{p}_S)}, U_{q}(\frak{l}_S)$ and $U_{q}({{\frak p}_S})$-module
$V$.
\begin{lemma}
Any $X \in U_{q}(\mathfrak{l}_S)$ acts on a quantum generalized Verma modules by
\[
X \triangleright \bigl(a \otimes v\bigr)
= \sum ad_{L}(X_{(1)})(a) \otimes X_{(2)} \triangleright v .
\]
\end{lemma}

\begin{proof}
It is sufficient to check the claim for the generators 
$E_{i}, F_{i}, K_{h} \in U_{q}(\mathfrak{l}_{S})$.
As for $E_{i}$ we have   
$\Delta(E_{i}) = E_{i}\otimes K_{i} + 1 \otimes E_{i}$, so that
\begin{align*}
&\sum ad_{L}((E_{i})_{(1)})(a) \otimes (E_{i})_{(2)} \triangleright v 
= ad_{L}(E_{i})(a) \otimes K_{i}\triangleright v
   + ad_{L}(1)(a)\otimes E_{i}\triangleright v \\
&= (E_{i}aK_{i}^{-1} - aE_{i}K_{i}^{-1})\otimes K_{i}\triangleright v
   + a \otimes E_{i}\triangleright v 
	= E_{i}a \otimes v = E_{i}\triangleright \bigl(a\otimes v\bigr).
\end{align*}
Analogous result holds for $F_{i}$.  
In the case of $K_{j}$, since $\Delta(K_{j}) = K_{j}\otimes K_{j}$, we obtain
\begin{align*}
&\sum ad_{L}((K_{j})_{(1)})(a)\otimes (K_{j})_{(2)}\triangleright v 
= ad_{L}(K_{j})(a)\otimes K_{j}\triangleright v 
= K_{j}aK_{j}^{-1}\otimes K_{j}\triangleright v \\
&= K_{j}a \otimes v 
= K_{j}\triangleright \bigl(a\otimes v\bigr).
\end{align*}
\end{proof}

We proceed in the construction of homomorphisms between quantum generalized Verma modules 
of scalar type. In particular we prove that the quantum determinant $\mathcal{O}_{\det}$ and
its powers, see Definition \ref{qdeterminant}, 
induce non-trivial homomorphisms between quantum generalized 
Verma modules of scalar type for $U_q(\mathfrak{sl}_4)$.

We start by the construction of $U_q(\mathfrak{sl}_4)$-equivariant map
\begin{eqnarray}\label{detqconstruction}
\varphi_1 : U_q(\mathfrak{sl}_4)\otimes_{U_q(\frak{p})} \mathbb{C}_{\lambda_1} 
& \longrightarrow & U_q(\mathfrak{sl}_4)\otimes_{U_q(\frak{p})} \mathbb{C}_{\mu_1},
\\ \nonumber
1 \otimes 1_{\lambda_1} & \mapsto &
\varphi_1(1 \otimes 1_{\lambda_1}):=\mathcal{O}_{\det} \otimes 1_{\mu_1}
\end{eqnarray}
for some characters $\lambda_1,\mu_1$ of $U_q(\frak{p})$ to be determined. We denoted
by $1_{\lambda_1}$ and $1_{\mu_1}$ the basis elements of $\mathbb{C}_{\lambda_1}$ and
$\mathbb{C}_{\mu_1}$, respectively.  
 Since $\mathcal{O}_{\det}$ is $U_q(\frak{l}_s)$-invariant, Lemma~\ref{lemma:q-deformed det}, 
we only need to check its equivariance of the action for the central element
$K_C = K_1 K_2^2 K_3$:
\begin{eqnarray}
K_C \triangleright \mathcal{O}_{\det} = q^{-4}\,\mathcal{O}_{\det}.
\end{eqnarray}
On the one hand
\[
\varphi_1\big( K_C \triangleright (1 \otimes 1_{\lambda_1}) \big) 
= \varphi_1(q^{\lambda_1}\, 1 \otimes 1_{\lambda_1})
= q^{\lambda_1}\, \mathcal{O}_{\det} \otimes 1_{\mu_1},
\]
while on the other hand
\[
\begin{aligned}
K_C \triangleright \varphi_1(1 \otimes 1_{\lambda_1}) 
= K_C \triangleright (\mathcal{O}_{\det} \otimes 1_{\mu_1}) 
= q^{\mu_1-4} \, \mathcal{O}_{\det} \otimes 1_{\mu_1}.
\end{aligned}
\]
The required $K_C$-equivariance of $\varphi_1$ then implies $q^{\lambda_1} = q^{\mu_1-4}$, hence
\begin{eqnarray}\label{lambdamu}
\mu_1 = \lambda_1 + 4.
\end{eqnarray}
 We now verify that $\mathcal{O}_{\det} \otimes 1_{\lambda_1+4}$ is a highest weight vector 
in $M(\lambda_1+4)$. Since $\mathcal{O}_{\det}$ is $U_q(\frak{l})$-invariant, the only additional 
condition comes from the generator $E_2$ responsible for the highest weight condition
\[
E_2 \triangleright (\mathcal{O}_{\det} \otimes 1_{\lambda_1+4}) = 0.
\]
By Lemma~\ref{lemma:E2_action}, we get
\[
E_2 \triangleright (\mathcal{O}_{\det} \otimes 1_{\lambda_1+4})
= (1+q^{-2})F_{1}F_{3}F_{2}\otimes \Big( \frac{-qK_2 + q^{-1}K_2^{-1}}{q-q^{-1}} \Big) \triangleright 1_{\lambda_1+4}.
\]
Because $K_2$ acts on the $1$-dimensional representation ${\mathbb C}_{\lambda_1+4}$ by
\[
K_2 \triangleright 1_{\lambda_1+4} = q^{(\lambda_1+4)} \, 1_{\lambda_1+4},
\]
we compute
\[
\Big( \frac{-qK_2 + q^{-1}K_2^{-1}}{q-q^{-1}} \Big) \triangleright 1_{\lambda_1+4}
= \frac{-q \, q^{\lambda_1+4} + q^{-1} q^{-\lambda_1-4}}{q-q^{-1}} \, 1_{\lambda_1+4}.
\]

This vanishes if and only if
\[
- q^{1+(\lambda_1+4)} + q^{-1-(\lambda_1+4)} = 0,
\]
which implies $\lambda_1 = -5$ and so 
$\mathcal{O}_{\det} \otimes 1_{\lambda_{1} + 4}$ 
is a highest weight vector in $M(-1)$.

Since $\mathcal{O}_{\det}$ is $U_q(\frak{l})$-equivariant, the map $\varphi_1$ is compatible 
with the adjoint action of $U_q(\frak{l})$. The highest weight condition above guarantees its invariance 
under $E_2$. As for $F_2$, note that the adjoint action of $U_q(\frak{n}_{-})$ on $\mathcal{O}_{\det}$ 
is trivial, so $F_2$ also commutes with $\varphi_1$.  
In conclusion, for $q\in \mathbb{C}\setminus \lbrace 0, 1\rbrace$,
$
\varphi_1 \;\in\; \mathrm{Hom}_{U_q(\mathfrak{sl}_4)}\!\big(M(-5 ), M(-1)\big)
$
gives a nontrivial $U_q(\mathfrak{sl}_4)$-equivariant homomorphisms of quantum 
generalized Verma modules. In the following theorem we show that the preceding process of 
constructing $U_q(\mathfrak{sl}_4)$-homomorphisms between quantum generalized Verma modules 
of scalar type is inductive.

\begin{theorem}\label{prop:hom-verma-n}
For each $n\in\mathbb{N}$ and $q\in \mathbb{C}\setminus \lbrace 0, 1\rbrace$, consider the map
\begin{eqnarray}
\varphi_n : M(-(3n+2))  \;\longrightarrow\; M(n-2),
\end{eqnarray}
induced by 
\begin{eqnarray}
\varphi_n(1 \otimes 1_{-(3n+2)} ) \;=\; \mathcal{O}_{\det}^n \otimes 1_{n-2}.
\end{eqnarray}
Then $\varphi_n$ defines a non-trivial $U_q(\mathfrak{sl}_4)$-equivariant homomorphisms between 
quantum generalized scalar Verma modules,
$$
\varphi_n \in \mathrm{Hom}_{U_q(\mathfrak{sl}_4)}\big(M(-(3n+2)), \, M(n-2) \big).
$$
\end{theorem}
\begin{proof}
We shall first prove that for every integer $n\in\mathbb{N}$ there is a relation between $E_2$ and 
$\mathcal{O}_{\det}^{\,n}$ in $U_q(\mathfrak{sl}_4)$, satisfying
\begin{eqnarray}\label{eq:E_2-recursive}
E_2 \,\mathcal{O}_{\det}^{\,n}
=
\mathcal{O}_{\det}^{\,n} E_2
\;+\;
\sum_{r=0}^{n-1} \mathcal{O}_{\det}^{\,r} [E_2, \mathcal{O}_{\det}] \, \mathcal{O}_{\det}^{\,n-1-r}.
\end{eqnarray}
We show this formula by mathematical induction. For $n=1$, the claim is elementary.   
Assume that the formula holds for $n-1$, i.e.,
\[
E_2 \,\mathcal{O}_{\det}^{\,n-1} = \mathcal{O}_{\det}^{\,n-1} E_2 + \sum_{r=0}^{n-2} \mathcal{O}_{\det}^{\,r} [E_2, \mathcal{O}_{\det}] \, \mathcal{O}_{\det}^{\,n-2-r}.
\]

Then we have
\begin{align*}
E_2 \mathcal{O}_{\det}^n 
&= E_2 (\mathcal{O}_{\det}^{\,n-1} \mathcal{O}_{\det}) \\
&= \big(\mathcal{O}_{\det}^{\,n-1} E_2 + \sum_{r=0}^{n-2} \mathcal{O}_{\det}^{\,r} [E_2, \mathcal{O}_{\det}] \, \mathcal{O}_{\det}^{\,n-2-r}\big) \mathcal{O}_{\det} \\
&= \mathcal{O}_{\det}^{\,n-1} E_2 \mathcal{O}_{\det} + \sum_{r=0}^{n-2} \mathcal{O}_{\det}^{\,r} [E_2, \mathcal{O}_{\det}] \, \mathcal{O}_{\det}^{\,n-1-r} \\
&= \mathcal{O}_{\det}^{\,n-1} (\mathcal{O}_{\det} E_2 + [E_2, \mathcal{O}_{\det}]) + \sum_{r=0}^{n-2} \mathcal{O}_{\det}^{\,r} [E_2, \mathcal{O}_{\det}] \, \mathcal{O}_{\det}^{\,n-1-r} \\
&= \mathcal{O}_{\det}^n E_2 + \sum_{r=0}^{n-1} \mathcal{O}_{\det}^{\,r} [E_2, \mathcal{O}_{\det}] \, \mathcal{O}_{\det}^{\,n-1-r}.
\end{align*}
We use the formula \eqref{OdetE2} in Lemma~\ref{lemma:E2_action}
and substitute it into \ref{eq:E_2-recursive}:
\begin{equation}\label{eq: E_2-recur-expansion}
\begin{aligned}
E_2\mathcal{O}_{\det}^{\,n}
={}&\mathcal{O}_{\det}^{\,n}E_2\\
&+(1+q^{-2})\sum_{r=0}^{n-1}
\mathcal{O}_{\det}^{\,r}F_2F_1F_3
\left(\frac{-q^{-1}K_2+qK_2^{-1}}{q-q^{-1}}\right)
\mathcal{O}_{\det}^{\,n-1-r}\\
&+(1+q^{-2})\sum_{r=0}^{n-1}
\mathcal{O}_{\det}^{\,r}F_1F_2F_3
\left(\frac{K_2-K_2^{-1}}{q-q^{-1}}\right)
\mathcal{O}_{\det}^{\,n-1-r}\\
&+q^{-2}\sum_{r=0}^{n-1}
\mathcal{O}_{\det}^{\,r}F_3F_2F_1
\left(\frac{K_2-K_2^{-1}}{q-q^{-1}}\right)
\mathcal{O}_{\det}^{\,n-1-r}\\
&+(1+q^{-2})\sum_{r=0}^{n-1}
\mathcal{O}_{\det}^{\,r}F_1F_3F_2
\left(\frac{-qK_2+q^{-1}K_2^{-1}}{q-q^{-1}}\right)
\mathcal{O}_{\det}^{\,n-1-r}.
\end{aligned}
\end{equation}

The last summation term on the right hand side of the 
last equality can be re-arranged into
\begin{equation}\label{eq:re-arranged}
(1+q^{-2})\sum_{r=0}^{n-1}
\mathcal{O}_{\det}^{\,r}F_1F_3F_2\mathcal{O}_{\det}^{\,n-1-r}
\left(\frac{-q^{-(2n-2r-3)}K_2+q^{(2n-2r-3)}K_2^{-1}}{q-q^{-1}}\right),
\end{equation}
\medskip
so we can establish the set of homomorphisms $\varphi_n$, $n\in\mathbb{N}$. The case $n=1$ was 
already discussed in \eqref{detqconstruction}.  
As in the case $n=1$, we compute the characters $\lambda_{n}, \mu_{n}$ such that $\varphi_{n}$ 
is an $U_q(\frak{sl}_4)$-homomorphism between quantum generalized Verma modules $M(\lambda_{n})$ 
and $M(\mu_{n})$ for each $n\in\mathbb{N}$.
By Lemma~\ref{lemma:central element}, 
\begin{eqnarray}
K_C \triangleright \mathcal{O}_{\det} = q^{-4} \mathcal{O}_{\det}, \qquad
K_C \triangleright \mathcal{O}_{\det}^n = (q^{-4} \mathcal{O}_{\det})^n = q^{-4n} \mathcal{O}_{\det}^n,
\end{eqnarray}
and so the equivariance for $K_C$ requires
\begin{eqnarray}
\mu_n = \lambda_n + 4n.
\end{eqnarray}
The condition on $\mathcal{O}_{\det}^n \otimes 1_{\lambda_n+4n}$ to be a highest weight vector is 
consequence of \ref{eq: E_2-recur-expansion} and \ref{eq:re-arranged}. Therefore, the required condition becomes
\begin{equation}
\sum_{r=0}^{n-1}\left(\frac{-q^{-(2n-2r-3)}K_2+q^{(2n-2r-3)}K_2^{-1}}{q-q^{-1}}\right) \triangleright 1_{\lambda_n+4n} = 0.
\end{equation}
Since $K_2 \triangleright 1_{\lambda_n+4n} = q^{(\lambda_n+4n)} 1_{\lambda_n+4n}$, this reduces to
\[
\sum_{r=0}^{n-1} - q^{(\lambda_{n}+ 2n + 2r+ 3)} + q^{-(\lambda_{n}+ 2n + 2r+ 3)} = 0,
\]
and we obtain the solutions $\lambda_{n}=-(3n+2)$ for $q\in \mathbb{C}\setminus \lbrace 0, 1\rbrace$. Thus, 
$\mathcal{O}_{\det}^n \otimes 1_{\lambda_{n} + 4n}$ is a highest weight vector in 
$M(n-2)$.  
To summarize, since $\mathcal{O}_{\det}$ is $U_q(\frak{l})$-invariant, the map $\varphi_{n}$ is compatible with the adjoint 
action of the quantum Levi subalgebra $U_q(\frak{l})$. The adjoint action of $F_2$ on $\mathcal{O}_{\det}^n$ is 
trivial because $U_q(\frak{n}_{-})$ acts trivially on itself. Therefore, $\varphi_n$ gives a nontrivial 
$U_q(\mathfrak{sl}_4)$-equivariant homomorphisms between quantum generalized Verma modules of scalar type
$$
\varphi_n \in \mathrm{Hom}_{U_q(\mathfrak{sl}_4)}\big( M(-(3n+2)), \, M(n-2)\big).
$$
for each $n \in \mathbb{N}$.
\end{proof}

In the classical limit $q\to 1$, $U(\mathfrak{sl}_4)$-homomorphisms between 
generalized Verma modules induced by the determinant admit representation
theoretical characterization in terms of the Weyl group (affine, or dot) 
action on their highest weights, see e.g. 
\cite[Example~4.3.5]{baston2016penrose}. Therefore, it is desirable to
obtain analogous description in the case of quantum generalized Verma 
modules. To compare the weights used throughout the article with the representation
theoretical convention used in \cite{baston2016penrose}, we note that 
the convention for $\mathfrak{sl}_4$-weights used in \cite{baston2016penrose} is
given by three-component vector $(a,b,c)$ corresponding to the representative 
$(a,b,c,0)$. In the trace-free realization of $\mathfrak{sl}_4$, one obtains
\[
(a,b,c)
\longmapsto
\left(
\frac{3a+2b+c}{4},
\frac{-a+2b+c}{4},
\frac{-a-2b+c}{4},
\frac{-a-2b-3c}{4}
\right),
\]
or equivalently, written in terms of $\mathfrak{sl}_4$ fundamental weights 
$$
\varpi_1=\frac14(3,-1,-1,-1),
\varpi_2=\frac14(2,2,-2,-2),
\varpi_3=\frac14(1,1,1,-3),
$$
this becomes
\[
(a,b,c)
\longmapsto
a\varpi_1+ b\varpi_2+ c\varpi_3.
\]

 Let $\lambda, \mu\in \mathfrak{h}^*$ be the highest weights of quantum generalized Verma modules 
$M(\lambda)$ and $M(\mu)$, and $\chi_{\lambda}$ and $\chi_{\mu}$ the central characters associated 
to the weights $\lambda$ and $\mu$, respectively. We are interested in the case $\mathfrak{sl}_4$ 
and the pair $\lambda,\mu$ for which 
$\mathrm{Hom}_{U_q(\mathfrak{sl}_4)}(M(\lambda), M(\mu))$ is non-trivial and induced by the quantum 
determinant (see Theorem~\ref{prop:hom-verma-n}). Then $\chi_{\lambda}=\chi_{\mu}$, and it follows 
from the quantum analogue of the Harish--Chandra's theorem \cite[Theorem~46]{klimyk2012quantum} that 
there exists $w\in \mathcal{W}_{\frak{sl}_4}$ such that $\mu= w\cdot \lambda$. 

Hence the quantum analogue of the example in \cite[Example~4.3.5]{baston2016penrose} looks as follows. 
We first parametrize the characters $q^{-(3n+2)\varpi_2}$ and $q^{(n-2)\varpi_2}$ obtained in 
$U_q(\frak{sl}_4)$-homomorphisms via $n$-th power of $\mathcal{O}_{\det}$, cf. Theorem~\ref{prop:hom-verma-n}, 
by their shifts given by 
$q$-power of the $n$-th multiple of $\rho$-shift for our parabolic subalgebra (equal to $n\varpi_2$) 
as it follows from the Harish-Chandra theorem. Hence their $\rho$-shifted weights are given by 
$\lambda'_n=q^{-(2n+2)\varpi_2}$ and $\mu'_{n}= q^{(-2+2n)\varpi_2}$, respectively.
We use $\mathfrak{sl}_4$ Weyl group coset representatives from the Hasse diagram 
\cite[Chapter~4]{baston2016penrose}),
\[
W^{\frak{p}}=\text{coset representatives}=
\{e, s_2, s_1s_2, s_3s_2, s_1s_3s_2, s_2s_1s_3s_2\}
\]
in order to generate the orbit of $q$-weights
\begin{eqnarray*}
  & & e\cdot q^{\mu'_n}= q^{e\cdot(2n-2)\varpi_2}=q^{(2n-2)\varpi_2},\,
    s_2\cdot q^{\mu'_n}=q^{(2n-1)\varpi_1-2n\varpi_2+(2n-1)\varpi_3},
\nonumber \\
  & & s_1s_2\cdot q^{\mu'_n}=q^{-(2n+1)\varpi_1+(2n-1)\varpi_3},\,
    s_3s_2\cdot q^{\mu'_n}= q^{(2n-1)\varpi_1-(2n+1)\varpi_3},
\nonumber \\
  & & s_1s_3s_2\cdot q^{\mu'_n}= q^{-(2n+1)\varpi_1+2n \varpi_2-(2n+1)\varpi_3},\,
    s_2s_1s_3s_2\cdot q^{\mu'_n}=q^{-(2n+2)\varpi_2} .
\end{eqnarray*}

     \section{Quantum Weyl algebra and quantum generalized Verma modules}

The aim of the present section is a realization of quantum generalized Verma 
modules in quantum Weyl algebras constructed on the nilradical for the parabolic
decomposition of the Lie algebra $\frak{g}$. It is well known that the quantized 
universal enveloping algebra $U_q(\frak{g})$ of $\frak{g}$ decomposes as the tensor 
product of universal enveloping algebras of the Levi subalgebra and the positive and 
negative nilpotent radicals associated to its parabolic decomposition, 
cf. {\cite{klimyk2012quantum}}. In particular, the Poincaré--Birkhoff--Witt (PBW) 
theorem for $U_q(\frak{g})$ implies 
\[
U_q(\frak{g}) \simeq U_q(\frak{n}_{-}) \otimes U_q(\frak{l}) \otimes U_q(\frak{p}_{+}).
\]
We already discussed several quantized universal algebras associated to our
parabolic decomposition of $\frak{g}=\frak{sl}_4$ in the previous section, where 
$U_{q}(\frak{n}_{-})$ is generated by the quantum root vectors
$\theta_{11} = [F_1, F_2]_{q^{-1}}$, $\theta_{12} = F_2$, 
$\theta_{21} = [F_3, [F_1, F_2]_{q^{-1}}]_{q^{-1}}$, 
and $\theta_{22} = [F_3, F_2]_{q^{-1}}$ and so it is given by $\mathbb{C}$-linear span 
\[
U_q(\frak{n}_{-}) = \Bigl\langle \theta_{11}^{t_{11}} \theta_{12}^{t_{12}} \theta_{21}^{t_{21}} \theta_{22}^{t_{22}} : t_{ij} \in \mathbb{N}_0, \, 1 \le i,j \le 2
 \Bigr\rangle.
\]
By \cite[Proposition 2.33]{berenstein2008braided}, for any $d,k \ge 1$ there is an algebra isomorphism
\[
S_q(M_{d\times k}) \cong \mathbb{C}_q[M_{d\times k}]
\]
with $S_q(M_{d\times k})$ denoting the quantum symmetric algebra on the vector space $M_{d\times k}$. 
Consequently, $\mathbb{C}_q[M_{d\times k}]$ admits a PBW-type basis for which every basis element can 
be written in terms of generating commuting coordinate functions $x_{ij}$ as
\[
x_{11}^{t_{11}} x_{12}^{t_{12}} \cdots x_{1k}^{t_{1k}} x_{21}^{t_{21}} \cdots x_{dk}^{t_{dk}}, \quad t_{ij} \in \mathbb{N}_0, \; 1 \le i \le d, \, 1 \le j \le k.
\]
In order to apply it to our context, we denote by $\mathbb{C}_q[\frak{n}_{-}^{*}]$ the $q$-deformation of 
the coordinate algebra of the quantum vector space $\frak{n}_{-}^{*}$, the linear dual of $\frak{n}_{-}$. 
Then there is a vector space isomorphism
\[
\phi_q: U_{q}(\mathfrak{n}_{-})\longrightarrow \mathbb{C}_{q}[\mathfrak{n}^{*}_{-}]
\]
induced by the map between basis elements
\[
\theta_{11}^{t_{11}} \theta_{12}^{t_{12}} \theta_{21}^{t_{21}} \theta_{22}^{t_{22}} \mapsto x_{11}^{t_{11}} x_{12}^{t_{12}} x_{21}^{t_{21}} x_{22}^{t_{22}} .
\]
We introduce an algebra endomorphism of $\mathbb{C}_q[\frak{n}_{-}^{*}]$ defined by
\[
q^{x_{ij} \partial_{x_{ij}}} : \mathbb{C}_q[\frak{n}_{-}^{*}] \to \mathbb{C}_q[\frak{n}_{-}^{*}], \quad q^{x_{ij}\partial_{x_{ij}}}(x_{kl}) = q^{\delta_{ik}\delta_{jl}} x_{kl},
\]
and the $q$-derivatives of $\mathbb{C}_q[\frak{n}_{-}^{*}]$
\begin{eqnarray}
\partial_q^{ij} := \frac{q^{x_{ij}\partial_{x_{ij}}} - q^{-x_{ij}\partial_{x_{ij}}}}{x_{ij}(q-q^{-1})}, \quad 1 \le i,j \le 2,
\end{eqnarray}
satisfying
\begin{eqnarray}\label{quantumFourier}
\partial_q^{ij}(x_{kl}) = \delta_{ik}\delta_{jl}.
\end{eqnarray}
We refer to \cite{klimyk2012quantum} for further details on $q$-differential operators.

In the next definition we introduce quantum analogue of classical Weyl algebra,
which allows a convenient realization of the objects of our main interest.
\begin{definition}[Quantum Weyl algebra, \cite{hayashi1990q}]\label{def:quantum Weyl algebra} 
The \emph{quantum Weyl algebra} $\mathcal{W}^{q}_{\mathcal{O}_q(Gr(4,2))}(\frak{n}_{-}^{*})$ 
associated to the negative nilradical $\frak{n}_{-}$ is the unital associative $\mathbb{C}(q)$-algebra 
generated by 
\begin{eqnarray}
x_{ij}, \quad q^{x_{ij}\partial_{x_{ij}}}, \quad q^{-x_{ij}\partial_{x_{ij}}}, \quad \partial_q^{ij}, \quad 1 \le i,j \le 2,
\end{eqnarray}
subject for all $1 \le i,j, k, l \le 2$ to the relations
$$q^{x_{ij}\partial_{x_{ij}}} q^{-x_{ij}\partial_{x_{ij}}}= q^{-x_{ij}\partial_{x_{ij}}}q^{x_{ij}\partial_{x_{ij}}}=1,$$
     $$x_{ij}x_{kl}= x_{kl}x_{ij}, \hspace{1cm} \partial_{q}^{ij}\partial_{q}^{kl}= \partial_{q}^{kl}\partial_{q}^{ij},$$
     $$q^{x_{ij}\partial_{x_{ij}}}x_{ij}= qx_{ij}q^{x_{ij}\partial_{x_{ij}}},$$
     $$q^{x_{ij}\partial_{x_{ij}}}\partial_{q}^{ij}= q^{-1}\partial_{q}^{ij}q^{x_{ij}\partial_{x_{ij}}},$$
     $$\partial_{q}^{ij}x_{ij}- qx_{ij}\partial_{q}^{ij}= q^{-x_{ij}\partial_{x_{ij}}},$$
     $$\partial_{q}^{ij}x_{ij}- q^{-1}x_{ij}\partial_{q}^{ij}= q^{x_{ij}\partial_{x_{ij}}}.$$
\end{definition}
The algebra $\mathcal{W}^{q}_{\mathcal{O}_q(Gr(4,2))}(\frak{n}_{-}^{*})$ can be realized as a subalgebra 
of $\operatorname{End}(\mathbb{C}_q[\frak{n}_{-}^{*}])$, and in the next step we describe a representation 
of $U_q(\frak{l})$ in $\mathcal{W}^{q}_{\mathcal{O}_q(Gr(4,2))}(\frak{n}_{-}^{*})$.
\begin{lemma}\label{levi-weyl}
There exists an algebra homomorphism 
\[
\omega_{q}\colon U_{q}(\mathfrak{l}) \;\longrightarrow\;
\mathcal{W}^{q}_{\mathcal{O}_{q}(Gr(4,2))}(\mathfrak{n}_{-}^{*}),
\]
given on generators by
\begin{align*}
\omega_q(E_1)
&=
-\sum_{k=1}^{2}
\prod_{l=k}^{2}
q^{-x_{l1}\partial_{x_{l1}}}
q^{2x_{l2}\partial_{x_{l2}}}
\,x_{k1}\partial_q^{k2},
\\[1ex]
\omega_q(F_1)
&=
-\sum_{k=1}^{2}
x_{k2}\partial_q^{k1}
\prod_{l=1}^{k}
q^{-2x_{l1}\partial_{x_{l1}}}
q^{x_{l2}\partial_{x_{l2}}},
\\[1ex]
\omega_q(E_3)
&=
\sum_{k=1}^{2}
x_{2k}\partial_q^{1k}
\prod_{l=1}^{k}
q^{-x_{1l}\partial_{x_{1l}}}
q^{2x_{2l}\partial_{x_{2l}}},
\\[1ex]
\omega_q(F_3)
&=
\sum_{k=1}^{2}
\prod_{l=k}^{2}
q^{-2x_{1l}\partial_{x_{1l}}}
q^{x_{2l}\partial_{x_{2l}}}
\,x_{1k}\partial_q^{2k},
\\[1ex]
\omega_q(K_1)
&=
\prod_{l=1}^{2}
q^{-x_{l1}\partial_{x_{l1}}}
q^{x_{l2}\partial_{x_{l2}}},
\\[1ex]
\omega_q(K_2)
&=
\left(\prod_{l=1}^{2}q^{-x_{1l}\partial_{x_{1l}}}\right)
\left(\prod_{k=1}^{2}q^{-x_{k2}\partial_{x_{k2}}}\right),
\\[1ex]
\omega_q(K_3)
&=
\prod_{l=1}^{2}
q^{x_{1l}\partial_{x_{1l}}}
q^{-x_{2l}\partial_{x_{2l}}}.
\end{align*}

\end{lemma}

\begin{proof}
It suffices to verify that $\omega_{q}$ respects the defining relations of 
$U_{q}(\mathfrak{l})$. 
Introducing the shorthand notation $A_{ij} := q^{x_{ij}\partial_{x_{ij}}}$, 
we get, for instance,
\[
\omega_{q}(E_{1}) = -\sum_{k=1}^{2}\prod_{l=k}^{2}A_{l1}^{-1}A_{l2}^{2}\,x_{k1}\partial_{q}^{k2}, 
\qquad
\omega_{q}(F_{1}) = -\sum_{k=1}^{2}x_{k2}\partial_{q}^{k1}\prod_{l=1}^{k}A_{l1}^{-2}A_{l2},
\]
and 
\[
\omega_{q}(K_{1}) = \prod_{l=1}^{2}A_{l1}^{-1}A_{l2}.
\]

For $1\leq i,j\leq 2$, one computes
\begin{align*}
\omega_{q}(E_{1})(x_{ij})
&= -\Bigl(A_{11}^{-1}A_{12}^{2}A_{21}A_{22}^{-1}x_{11}\partial_{q}^{12}
+ A_{21}^{-1}A_{22}^{2}x_{21}\partial_{q}^{22}\Bigr)(x_{ij}) \\
&= -\frac{q^{\delta_{1i}\delta_{2j}}- q^{-\delta_{1i}\delta_{2j}}}{q-q^{-1}}\,
   q^{-\delta_{1i}\delta_{1j}+2\delta_{1i}\delta_{2j}+\delta_{2i}\delta_{1j}-\delta_{2i}\delta_{2j}}
   \,x_{11}x_{12}^{-1}x_{ij} \\
&\qquad -\frac{q^{\delta_{2i}\delta_{2j}}- q^{-\delta_{2i}\delta_{2j}}}{q-q^{-1}}\,
   q^{-\delta_{2i}\delta_{1j}+2\delta_{2i}\delta_{2j}}\,x_{21}x_{22}^{-1}x_{ij}.
\end{align*}

Similarly,
\begin{align*}
\omega_{q}(F_{1})(x_{ij})
&= -\Bigl(x_{12}\partial_{q}^{11}A_{11}^{-2}A_{12}
+ x_{22}\partial_{q}^{21}A_{11}^{-1}A_{12}A_{21}^{-2}A_{22}\Bigr)(x_{ij}) \\
&= -\frac{q^{\delta_{1i}\delta_{1j}}- q^{-\delta_{1i}\delta_{1j}}}{q-q^{-1}}\,
   q^{-2\delta_{1i}\delta_{1j}+\delta_{1i}\delta_{2j}}\,x_{12}x_{11}^{-1}x_{ij} \\
&\qquad -\frac{q^{\delta_{2i}\delta_{1j}}- q^{-\delta_{2i}\delta_{1j}}}{q-q^{-1}}\,
   q^{-\delta_{1i}\delta_{1j}+\delta_{1i}\delta_{2j}-2\delta_{2i}\delta_{1j}+\delta_{2i}\delta_{2j}}
   \,x_{22}x_{21}^{-1}x_{ij},
\end{align*}
and for the Cartan generator 
\[
\omega_{q}(K_{1})(x_{ij}) 
= A_{11}^{-1}A_{12}A_{21}^{-1}A_{22}(x_{ij})
= q^{-\delta_{1i}\delta_{1j}+\delta_{1i}\delta_{2j}-\delta_{2i}\delta_{1j}+\delta_{2i}\delta_{2j}}x_{ij}.
\]
This then implies 
\begin{eqnarray} \nonumber
& \omega_{q}(E_{1}F_{1}-F_{1}E_{1}) 
= \omega_{q}\!\left(\frac{K_{1}-K_{1}^{-1}}{q-q^{-1}}\right), \,
\omega_{q}(K_{1}E_{1}K_{1}^{-1})(x_{ij}) = q^{2}\,\omega_{q}(E_{1})(x_{ij}), \\
& \omega_{q}(K_{1}F_{1}K_{1}^{-1})(x_{ij}) = q^{-2}\,\omega_{q}(F_{1})(x_{ij}), \nonumber
\end{eqnarray}
hence the defining relations among the generators of $U_{q}(\mathfrak{l})$ are preserved 
under~$\omega_{q}$ and this property extends to an algebra homomorphism as claimed.
\end{proof}
As a consequence of the Lemma,
$\mathbb{C}_{q}[\frak{n}_{-}^{*}]$ is an $U_{q}(\frak{l})$-module and $\phi_{q}$ induces 
isomorphism of $U_{q}(\frak{l})$-modules.
    Let $V$ be a finite-dimensional $U_{q}(\mathfrak{p})$-module. By the 
		Poincaré--Birkhoff--Witt theorem
$
U_{q}(\mathfrak{g}) \otimes_{U_{q}(\mathfrak{p})} V \cong U_{q}(\mathfrak{n}_{-}) \otimes V,
$  
so the use of $\phi_{q}$ induces isomorphism of $U_{q}(\mathfrak{l})$-modules
\[
U_{q}(\mathfrak{n}_{-}) \otimes V \cong \mathbb{C}_{q}[\mathfrak{n}_{-}^{*}] \otimes V.
\]  
This allows to introduce the isomorphism of $U_{q}(\mathfrak{l})$-modules
\[
\Psi_{V} : M(V)=U_{q}(\mathfrak{g})\otimes_{U_{q}(\frak{p})}V \longrightarrow U_{q}(\frak{n}_{-})\otimes V
\]  
by
\[
\Psi_{V} \bigl( ap \otimes v \bigr) = a \otimes (p \cdot v), 
\quad a \in U_{q}(\mathfrak{n}_{-}), \ p \in U_{q}(\mathfrak{p}), \ v \in V.
\] 
 \begin{lemma}\label{lemma:weylalgebra}
     Let $V, W$ be finite dimensional $U_{q}(\frak{p})$ modules. Then there exists a map 
     \[
\widetilde{?} \;:\; \mathrm{Hom}_{U_{q}(\mathfrak{g})}\bigl(M(V), M(W)\bigr)
    \;\longrightarrow\; \mathcal{W}^{q}_{\mathcal{O}_{q}(G/P)}(\mathfrak{n}_{-}^{*}) \otimes \mathrm{Hom}(V,W)
\]
defined by
\[
\varphi \;\longmapsto\; \widetilde{\varphi} := (\phi_{q}\otimes \mathrm{id}) \circ \Psi_{W} \circ \varphi \circ \Psi^{-1}_{V} \circ (\phi^{-1}_{q}\otimes \mathrm{id}).
\]
 \end{lemma}
\begin{proof}
Consider the commutative diagram
\[
\begin{tikzcd}
U_{q}(\mathfrak{g}) \otimes_{U_{q}(\mathfrak{p})} V 
    \arrow[rr, "\varphi"] \arrow[d, "\Psi_{V}"'] 
  & & U_{q}(\mathfrak{g}) \otimes_{U_{q}(\mathfrak{p})} W 
    \arrow[d, "\Psi_{W}"] \\
U_{q}(\mathfrak{n}_{-}) \otimes V
    \arrow[rr, "\bar{\varphi}"] \arrow[d, "\phi_{q}\otimes \mathrm{id}"'] 
  & & U_{q}(\mathfrak{n}_{-}) \otimes W 
    \arrow[d, "\phi_{q}\otimes \mathrm{id}"] \\
\mathbb{C}_{q}[\mathfrak{n}_{-}^{*}] \otimes V 
    \arrow[rr, "\widetilde{\varphi}"] 
  & & \mathbb{C}_{q}[\mathfrak{n}_{-}^{*}] \otimes W
\end{tikzcd}
\]
For $\varphi \in \mathrm{Hom}_{U_{q}(\mathfrak{g})}(M(V), M(W))$, the middle horizonal map is defined by
\[
\bar{\varphi} := \Psi_{W} \circ \varphi \circ \Psi^{-1}_{V}
\;:\; U_{q}(\mathfrak{n}_{-}) \otimes V
\;\longrightarrow\; U_{q}(\mathfrak{n}_{-}) \otimes W.
\]
Since $\varphi$ and $\Psi_{V}$ are all $U_{q}(\mathfrak{l})$-equivariant, it follows that $\bar{\varphi}$ is also $U_{q}(\mathfrak{l})$-equivariant.
The bottom horizontal arrow in the diagram
\[
\widetilde{\varphi}: \mathbb{C}_{q}[\mathfrak{n}_{-}^{*}] \otimes V
    \;\longrightarrow\; \mathbb{C}_{q}[\mathfrak{n}_{-}^{*}] \otimes W
\]
is defined as the composition
\[
\widetilde{\varphi} := (\phi_{q}\otimes \mathrm{id}) \circ \Psi_{W} \circ \varphi \circ \Psi^{-1}_{V} \circ (\phi^{-1}_{q}\otimes \mathrm{id}).
\]
Consequently, $\widetilde{\varphi}$ is realized as a $q$-differential operator acting on the $q$-deformation of the coordinate 
algebra via conjugation by $\phi_{q}$. Therefore,
\[
\widetilde{\varphi} \;\in\; \mathcal{W}^{q}_{\mathcal{O}_{q}(G/P)}(\mathfrak{n}_{-}^{*}) \otimes \mathrm{Hom}(V, W),
\]
as we claimed.
\end{proof}

         \begin{corollary}
           If we specialize Lemma~\ref{lemma:weylalgebra} to one dimensional $U_{q}(\frak{p})$-modules $\mathbb{C}_{-(3n+2)}$ and $\mathbb{C}_{n-2}$ (cf., Proposition~\ref{prop:hom-verma-n}), the sequence $\lbrace \mathcal{O}^{n}_{\det}\rbrace_{n\geq 1}$ yields a collection of $U_{q}(\frak{sl}_4)$-equivariant 
					homomorphisms 
					$$\widetilde{\varphi}_{n}\in \mathcal{W}^{q}_{\mathcal{O}_{q}(Gr(4,2))}(\frak{n}_{-}^{*})\otimes \mathrm{Hom}(\mathbb{C}_{-(3n+2)}, \mathbb{C}_{n-2}),
					\, n\in{\mathbb{N}}.$$
         \end{corollary}


         \subsection{The representation action of $U_{q}(\frak{g})$ on $\mathbb{C}_{q}[\frak{n}_{-}^{*}]\otimes V$}
        Let us consider $U_{q}(\frak{p})$-module $V$. The representation action of $U_{q}(\frak{g})$ 
				on $\mathbb{C}_{q}[\frak{n}_{-}^{*}]\otimes V$ 
				is defined for $X\in U_{q}(\frak{g}),\, f\otimes v\in \mathbb{C}_{q}[\frak{n}_{-}^{*}]\otimes V$ by 
\begin{eqnarray} 
X\triangleright (f\otimes v):= (\phi_{q}\otimes \mathrm{id})\circ \Psi_{V}(X\triangleright \Psi^{-1}_{V}(\phi^{-1}_{q}(f)\otimes v)) .
\end{eqnarray}
Restricting this action to the subalgebras 
\(U_{q}(\mathfrak{n}_{-})\) and \(U_{q}(\mathfrak{l})\), 
the actions specialize to 
								 \begin{eqnarray} \label{eq:action}
			&  &					 Y\triangleright (f\otimes v)= \omega_{q}(Y_{(1)})(f)\otimes Y_{(2)}\cdot v,\quad Y\in U_{q}(\frak{l}), \nonumber \\
			& & 						Z\triangleright (f\otimes v)= \phi_{q}(Z)f\otimes v, \quad Z\in U_{q}(\frak{n}_{-}).
			 \end{eqnarray}
	\begin{lemma}\label{lemma:universal enveloping-quantum weyl}
             Retaining the previous notation, let $V$ be a finite dimensional $U_{q}(\frak{p})$-module. Then the map
         \begin{eqnarray}
          \pi^{q}_{V}: U_{q}(\frak{g}) & \rightarrow & \mathcal{W}^q_{\mathcal{O}_q(G/P)}(\mathfrak{n}^*_{-})\otimes \mathrm{End}(V),
         \nonumber \\ 
        X & \mapsto & \pi^{q}_{V}(X)
				\end{eqnarray}
        is given by the action realized on $f\otimes v \in \mathbb{C}_{q}[\frak{n}_{-}^{*}]\otimes V$ via  
				\begin{eqnarray}
				\pi^{q}_{V}(X)(f\otimes v)= (\phi_{q}\otimes \mathrm{id})\circ \Psi_{V}(X\triangleright \Psi^{-1}_{V}(\phi^{-1}_{q}(f)\otimes v)) 
				\in \mathbb{C}_{q}[\frak{n}_{-}^{*}]\otimes V
				\end{eqnarray}
				and is a homomorphism of unital associative algebras.
         \end{lemma}
         \begin{proof}
             In order to show that \( \pi^{q}_{V} \) is an algebra homomorphism,
 \[            
\pi^{q}_{V}(XX^{'}) = \pi^{q}_{V}(X) \circ \pi^{q}_{V}(X^{'}), \quad  X,X^{'} \in U_q(\mathfrak{g})
\]
we compute the left-hand side
\[
\pi^{q}_{V}(XX^{'})(f \otimes v) 
= (\phi_{q}\otimes \mathrm{id})\circ \Psi_{V}((XX^{'})\triangleright \Psi^{-1}_{V}(\phi^{-1}_{q}(f)\otimes v)).
\]
as well as the right-hand side
\[
\begin{aligned}
& \pi^{q}_{V}(X) \left( \pi^{q}_{V}(X^{'})(f \otimes v) \right)
= \pi^{q}_{V}(X) \left( (\phi_q \otimes \mathrm{id}) \circ \Psi_{V} \left( X^{'} \triangleright \Psi^{-1}_{V}(\phi^{-1}_q(f) \otimes v) \right) \right) \\
&= (\phi_q\otimes \mathrm{id}) \circ \Psi_{V} \left( X \triangleright \Psi^{-1}_{V} \left( \phi^{-1}_q \left( (\phi_q \otimes \mathrm{id}) \circ \Psi_{V} (X^{'} \triangleright \Psi^{-1}_{V}(\phi^{-1}_q(f) \otimes v)) \right) \right) \right).
\end{aligned}
\]
The identities $\phi_q \circ \phi_q^{-1} = \mathrm{id}, \Psi_{V} \circ \Psi_{V}^{-1} = \mathrm{id}$ allow the simplification
\[
\pi^{q}_{V}(X) \left( \pi^{q}_{V}(X^{'})(f \otimes v) \right) 
= (\phi_q \otimes \mathrm{id}) \circ \Psi_{V} \left( X \triangleright (X^{'} \triangleright \Psi^{-1}_{V}(\phi^{-1}_q(f) \otimes v)) \right).
\]
Since $(X \triangleright)\circ (X^{'} \triangleright) = (XX^{'}) \triangleright$, we conclude
\begin{eqnarray} \nonumber
& \pi^{q}_{V}(X) \circ \pi^{q}_{V}(X^{'})(f \otimes v) 
= (\phi_q \otimes \mathrm{id}) \circ \Psi_{V} \left( (XX^{'}) \triangleright \Psi^{-1}_{V}(\phi^{-1}_q(f) \otimes v) \right) 
\\
& =  \pi^{q}_{V}(XX^{'})(f \otimes v)
\end{eqnarray}
and the claim about \( \pi^{q}_{V} \) follows.
         \end{proof}
				     Let us return back to the case of our main interest, $\frak{g}=\frak{sl}_4$ and its
						 parabolic subalgebra realizing ${\mathcal{O}_{q}(G/P)}$.
             By Lemma~\ref{lemma:universal enveloping-quantum weyl}, the quantum root spaces 
						\begin{eqnarray}\nonumber
						F_2, \, [F_1, F_2]_{q^{-1}},\,  [F_3, F_2]_{q^{-1}},\, [F_3, [F_1, F_2]_{q^{-1}}]_{q^{-1}}\in U_q(\frak{n}_{-})
						\end{eqnarray}
						act in the representation on $\mathbb{C}_q[\frak{n^*_{-}}]\otimes \mathbb{C}_{\lambda}$, for a general character $\lambda$
						of $U_q(\frak{l})$, by
             \begin{eqnarray}
             & & \pi^q_{\mathbb{C}_{\lambda}}(F_2)= x_{12}\otimes 1, \, \pi^q_{\mathbb{C}_{\lambda}}([F_1, F_2]_{q^{-1}})= x_{11}\otimes 1,
						 \\ \nonumber
						& &  \pi^q_{\mathbb{C}_{\lambda}}([F_3, F_2]_{q^{-1}}= x_{22}\otimes 1, \,
             \pi^q_{\mathbb{C}_{\lambda}}([F_3, [F_1, F_2]_{q^{-1}}]_{q^{-1}})= x_{21}\otimes 1 .
						\end{eqnarray}
             					
\begin{lemma}
The representation of $E_2\in U_q(\frak{p}_{+})$, acting on 
$\mathbb{C}_q[\frak{n^*_{-}}]\otimes \mathbb{C}_{\lambda}$ 
for some character $\lambda$ of $U_q(\frak{l})$, is given by
        \[
\begin{aligned}
\pi_{\mathbb{C}_{\lambda}}^q(E_2)
= -{}&
q^{-(1+\lambda)}
\sum_{k=1}^{2}
x_{k2}\partial_q^{k1}\left(
\prod_{l=1}^{k}
q^{-2x_{l1}\partial_{x_{l1}}}
q^{x_{l2}\partial_{x_{l2}}}\right) \otimes 1
\\[2mm]
&\quad
- q^{-(2+\lambda)}(q-q^{-1})
\sum_{k=1}^{2}\sum_{j=1}^{2}
x_{k2}\partial_q^{k1}\left(
\prod_{l=1}^{k}
q^{-2x_{l1}\partial_{x_{l1}}}
q^{x_{l2}\partial_{x_{l2}}}\right)\cdot
\\
&\qquad\qquad\cdot\left(\prod_{r=j}^{2}
q^{-2x_{1r}\partial_{x_{1r}}}
q^{x_{2r}\partial_{x_{2r}}}
x_{1j}\partial_q^{2j}\right) \otimes 1
\\[2mm]
&\quad
-q^{-(1+\lambda)}
\sum_{j=1}^{2}
\prod_{r=j}^{2}
q^{-2x_{1r}\partial_{x_{1r}}}
q^{x_{2r}\partial_{x_{2r}}}
x_{1j}\partial_q^{2j} \otimes 1
+ (\frac{q^\lambda-q^{-\lambda}}{q-q^{-1}})\,1\otimes1.
\end{aligned}
\]
\end{lemma}
\begin{proof}
We use Lemma~\ref{lemma:universal enveloping-quantum weyl} to compute the action of $E_2$ on
$\mathbb{C}_q[\mathfrak n_-^*]\otimes \mathbb{C}_{\lambda}$.
The map $\varphi_q$ evaluates on quantum root spaces
\[
\theta_{11}=[F_1,F_2]_{q^{-1}},
\,
\theta_{12}=F_2, \,
\theta_{21}
=[F_3, [F_1,F_2]_{q^{-1}}]_{q^{-1}},
\,
\theta_{22}=[F_3,F_2]_{q^{-1}}
\]
as
\[
\varphi_q(\theta_{ij})=x_{ij}.
\]
The structural relations in Definition \ref{quantumrelations} give, for $\theta_{12}=F_2$,
\[
\begin{aligned}
E_2\theta_{12}=E_2F_2=F_2E_2+
\frac{K_2-K_2^{-1}}{q-q^{-1}}.
\end{aligned}
\]
As for the root $\theta_{11}=F_1F_2-q^{-1}F_2F_1$, we obtain
\[
\begin{aligned}
E_2\theta_{11}
&=
F_1
\left(
F_2E_2+
\frac{K_2-K_2^{-1}}{q-q^{-1}}
\right)
-q^{-1}
\left(
F_2E_2+
\frac{K_2-K_2^{-1}}{q-q^{-1}}
\right)F_1\\
&=
\theta_{11}E_2
+
F_1
\frac{K_2-K_2^{-1}}{q-q^{-1}}
-
q^{-1}
\frac{K_2-K_2^{-1}}{q-q^{-1}}F_1.
\end{aligned}
\]
Because $K_2F_1=qF_1K_2, \,
K_2^{-1}F_1=q^{-1}F_1K_2^{-1}$,
we have
\[
F_1
\frac{K_2-K_2^{-1}}{q-q^{-1}}
-
q^{-1}
\frac{K_2-K_2^{-1}}{q-q^{-1}}F_1
=
-q^{-1}F_1K_2^{-1}
\]
and so
\[
E_2\theta_{11}
=
\theta_{11}E_2-q^{-1}F_1K_2^{-1}.
\]
Analogously,
\[
E_2\theta_{22}
=
\theta_{22}E_2-q^{-1}F_3K_2^{-1}.
\]
Finally, $\theta_{21}=F_3\theta_{11}-q^{-1}\theta_{11}F_3$ results in
\[
E_2\theta_{21}
=
\theta_{21}E_2
-q^{-2}(q-q^{-1})F_1F_3K_2^{-1}.
\]
The collection of all previous identities together with PBW theorem 
determine the action of $E_2$, hence
\begin{eqnarray}
& \pi^q_{\mathbb{C}_{\lambda}}(E_2)(x_{11}\otimes 1_{\lambda})  =  
- q^{-1}1\otimes (F_1 K_{2}^{-1})\cdot 1_{\lambda}= -q^{-(1 + \lambda)} 1\otimes F_1 \cdot 1_{\lambda},
\nonumber \\
& \pi_{\mathbb{C}_{\lambda}}^q(E_2)(x_{12}\otimes 1_{\lambda})
=  1\otimes
(\frac{K_2-K_2^{-1}}{q-q^{-1}})\cdot 1_{\lambda}= (\frac{q^{\lambda} -q^{-\lambda}}{q-q^{-1}})\, 1\otimes 1_{\lambda},
\nonumber \\
& \pi_{\mathbb{C}_{\lambda}}^q(E_2)(x_{21}\otimes 1_{\lambda})
= -q^{-2}(q-q^{-1})1\otimes (F_{1}F_{3}K_{2}^{-1})\cdot 1_{\lambda} \nonumber \\
& = -q^{-(2+ \lambda)}(q-q^{-1})1\otimes (F_1F_3) \cdot 1_{\lambda},
\nonumber \\ \nonumber
& \pi_{\mathbb{C}_{\lambda}}^q(E_2)(x_{22}\otimes 1_{\lambda})
 =  -q^{-1}1\otimes (F_3 K_{2}^{-1})\cdot 1_{\lambda}= -q^{-(1+ \lambda)}1\otimes F_3 \cdot 1_{\lambda}.
\end{eqnarray}
Therefore, 
\begin{eqnarray}
\begin{aligned}
\pi_{\mathbb{C}_{\lambda}}^q(E_2)
= & -q^{-(1 + \lambda)}\omega_q\!\left(F_1\right)\otimes 1
 -q^{-(2 + \lambda)}(q-q^{-1})\omega_q\!\left(F_1F_3\right)\otimes 1\\
&
-q^{-(1+ \lambda)}\omega_q\!\left(F_3\right)\otimes 1 + (\frac{q^{\lambda} -q^{-\lambda}}{q-q^{-1}})\, 1\otimes 1.
\end{aligned}
\end{eqnarray}
Finally, we substitute quantum differential operator based on the identification 
obtained in the Lemma~\ref{levi-weyl} and this produces the desired formula for 
$\pi_{\mathbb{C}_{\lambda}}^q(E_2)$.
\end{proof}
 Recall the notation $x_{ij}$ for the generators of $\mathcal{W}^{q}_{\mathcal{O}_{q}(Gr(4,2))}(\frak{n}_{-}^{*})$ introduced in 
\ref{def:quantum Weyl algebra}. In this case we have the following explicit formula:
\begin{lemma}\label{lem:O-det representative}
             The element $\mathcal{O}_{\det}$ acts on $\mathbb{C}_q[\frak{n^*_{-}}]\otimes \mathbb{C}_{\lambda}$, 
						for a general character $\lambda$, by 
             \begin{eqnarray}
             \pi^{q}_{\mathbb{C}_{\lambda}}(\mathcal{O}_{\det})= (2x_{11}x_{22}- (q+q^{-1})x_{12}x_{21})\otimes 1
						\in \mathcal{W}^{q}_{\mathcal{O}_{q}(Gr(4,2))}(\frak{n}_{-}^{*})\otimes \mathrm{End}(\mathbb{C}_{\lambda}).
             \end{eqnarray}
\end{lemma}
We notice the expected classical limit for $q\to 1$ given by determinant of the $2\times 2$ matrix.
\begin{lemma}
    The action of the $U_q(\frak{l})$ on $\mathbb{C}_q[\frak{n^*_{-}}]\otimes \mathbb{C}_{\lambda}$, 
						for some character $\lambda$ on $U_q(\frak{l})$, is given by 
 \begin{align*}
\pi^q_{\mathbb{C}_{\lambda}}(E_1)(f\otimes 1_{\lambda})
&=
\left(
-\sum_{k=1}^{2}
\prod_{l=k}^{2}
q^{-x_{l1}\partial_{x_{l1}}}
q^{2x_{l2}\partial_{x_{l2}}}
\,x_{k1}\partial_q^{k2}
\right)f\otimes 1_{\lambda},
\\[1ex]
\pi^q_{\mathbb{C}_{\lambda}}(F_1)(f\otimes 1_{\lambda})
&=
\left(
\sum_{k=1}^{2}
x_{k2}\partial_q^{k1}
\prod_{l=1}^{k}
q^{-2x_{l1}\partial_{x_{l1}}}
q^{x_{l2}\partial_{x_{l2}}}
\right)f\otimes 1_{\lambda}
\\[1ex]
\pi^q_{\mathbb{C}_{\lambda}}(E_3)(f\otimes 1_{\lambda})
&=
\left(
\sum_{k=1}^{2}
x_{2k}\partial_q^{1k}
\prod_{l=1}^{k}
q^{-x_{1l}\partial_{x_{1l}}}
q^{2x_{2l}\partial_{x_{2l}}}
\right)f\otimes 1_{\lambda},
\\[1ex]
\pi^q_{\mathbb{C}_{\lambda}}(F_3)(f\otimes 1_{\lambda})
&=
\left(
\sum_{k=1}^{2}
\prod_{l=k}^{2}
q^{-2x_{1l}\partial_{x_{1l}}}
q^{x_{2l}\partial_{x_{2l}}}
\,x_{1k}\partial_q^{2k}
\right)f\otimes 1_{\lambda}
\\[1ex]
\pi^q_{\mathbb{C}_{\lambda}}(K_1)(f\otimes 1_{\lambda})
&=
\left(
\prod_{l=1}^{2}
q^{-x_{l1}\partial_{x_{l1}}}
q^{x_{l2}\partial_{x_{l2}}}
\right)f\otimes 1_{\lambda},
\\[1ex]
\pi^q_{\mathbb{C}_{\lambda}}(K_2)(f\otimes 1_{\lambda})
&=
q^{\lambda}
\left(
\prod_{l=1}^{2}q^{-x_{1l}\partial_{x_{1l}}}
\prod_{k=1}^{2}q^{-x_{k2}\partial_{x_{k2}}}
\right)f\otimes 1_{\lambda},
\\[1ex]
\pi^q_{\mathbb{C}_{\lambda}}(K_3)(f\otimes 1_{\lambda})
&=
\left(
\prod_{l=1}^{2}
q^{x_{1l}\partial_{x_{1l}}}
q^{-x_{2l}\partial_{x_{2l}}}
\right)f\otimes 1_{\lambda}.
\end{align*}

                                 \end{lemma}
\begin{proof}
    The proof of this Lemma follows directly from the equality~\ref{eq:action}, and the Lemma~\ref{levi-weyl}. We know by the equality~\ref{eq:action} that
    \begin{eqnarray}\nonumber
			&  &					 \pi^q_{\mathbb{C}_{\lambda}}(E_i)(f\otimes 1_{\lambda})= \omega_q(E_i)(f) \otimes 1_{\lambda} \\
								  \nonumber
			& & 				\pi^q_{\mathbb{C}_{\lambda}}(F_i)(f\otimes 1_{\lambda})= \omega_q(F_i)(f) \otimes 1_{\lambda} \\ 
            \nonumber
			& & 		\pi^q_{\mathbb{C}_{\lambda}}(K_i)(f\otimes 1_{\lambda})= \omega_q(K_i)(f) \otimes 1_{\lambda}
            \\
            \nonumber
            & &         \pi^q_{\mathbb{C}_{\lambda}}(K_2)(f\otimes 1_{\lambda})= q^{\lambda} \, \omega_q(K_2) (f) \otimes 1_{\lambda}
								 \end{eqnarray}
                                 for $i= 1,3$. We substitute $\omega_q(E_i), \omega_q(F_i), \omega_q(K_j)$ (for $j=1,2,3$) from the Lemma~\ref{levi-weyl}. Therefore, we get the desired formulas.
                        
\end{proof}
\begin{proposition}\label{prop:intertwiner}
Let $V, W$ be finite-dimensional $U_{q}(\frak{p})$-modules.  
Suppose that $\pi^{q}_{V}$ and $\pi^{q}_{W}$ denote the representations 
of $U_{q}(\frak{\frak{g}})$ in
\[
\mathcal{W}^{q}_{\mathcal{O}_{q}(G/P)}(\frak{n}_{-}^{*}) \otimes \mathrm{End}(V)
\quad \text{and} \quad
\mathcal{W}^{q}_{\mathcal{O}_{q}(G/P)}(\frak{n}_{-}^{*}) \otimes \mathrm{End}(W),
\]
respectively, described by Lemma~\ref{lemma:universal enveloping-quantum weyl}.  
Then, for every $\varphi \in \mathrm{Hom}_{U_{q}(\frak{g})}(M(V), M(W))$, the corresponding element 
\[
\widetilde{\varphi} \in \mathcal{W}^{q}_{\mathcal{O}_{q}(G/P)}(\frak{n}_{-}^{*}) \otimes \mathrm{Hom}(V,W),
\]
defined in Lemma~\ref{lemma:weylalgebra}, satisfies the intertwining relation
\[
\widetilde{\varphi} \circ \pi^{q}_{V}(X) \;=\; \pi^{q}_{W}(X) \circ \widetilde{\varphi},
\qquad \forall\, X \in U_{q}(\frak{g}).
\]
\end{proposition}
         \begin{proof}
            We prove 
						that $\widetilde{\varphi}(\pi^{q}_{V}(X)(f\otimes v))= \pi^{q}_{W}(X)(\widetilde{\varphi}(f\otimes v))$
						for any $f\otimes v\in \mathbb{C}_{q}[\frak{n}_{-}^{*}]\otimes V$.
            The left hand sides evaluates to
             \[
\begin{aligned}
\widetilde{\varphi} \bigl( \pi^{q}_{V}(X)(f \otimes v) \bigr) 
&= \widetilde{\varphi} \left( (\phi_q \otimes \mathrm{id}) \circ \Psi_{V} \bigl( X \triangleright \Psi^{-1}_{V}(\phi^{-1}_{q}(f) \otimes v) \bigr) \right) \\
&= (\phi_q \otimes \mathrm{id}) \circ \Psi_{W} \bigl( X \triangleright \Psi^{-1}_{W}(\phi^{-1}_{q}(f) \otimes T(v) \bigr).
\end{aligned}
\]
We used the linearity and compatibility of $\widetilde{\varphi}$ with $\phi_{q}^{-1}$ and $\Psi_{V}^{-1}$
in the second equality, and $T\in \mathrm{Hom}(V,W)$ is the part of $\widetilde{\varphi}$ acting on the 
second component of the tensor product. As for the right hand side,
\[
\pi^{q}_{W}(X) \bigl( \widetilde{\varphi}(f \otimes v) \bigr) = \pi^{q}_{W}(X)(f \otimes T(v)) = (\phi_q \otimes \mathrm{id}) \circ \Psi_{W} \bigl( X \triangleright \Psi^{-1}_{W}(\phi^{-1}_q(f) \otimes T(v) \bigr).
\]
Because $f\otimes v\in \mathbb{C}_{q}[\frak{n}_{-}^{*}]\otimes V$ was chosen arbitrarily,
\(\widetilde{\varphi}\) intertwines the actions of \(\pi^{q}_{V}\) and \(\pi^{q}_{W}\), and
the proof is complete.

         \end{proof}
				
This result applies to the case of our main interest, $\frak{g}=\frak{sl}_{4}$ and $G/P=Gr(4,2)$.			
				
				
        \section{Duality pairing and quantum infinite jet operator}\label{dualitypairing}
In the present section we introduce the quantum analogue of the classical infinite jet operator 
in the framework of duality pairing between certain class of $U_q(\mathfrak g)$–modules and a class 
of $\mathcal O_q(G)$–comodules.  
The general construction yields an extended dual pairing between the quantum generalized Verma 
modules $U_q(\mathfrak g)\otimes_{U_q(\mathfrak{p})}V$ and the cotensor product 
$\mathcal O_q(G)\square_{\mathcal O_q(P)}V^*$, where $V^*=\mathrm{Hom}(V,{\mathbb C})$ denotes the 
right $\mathcal O_q(P)$-comodule dualizing the left $U_q(\mathfrak p)$-module $V$.  
In particular, we show that the pairing is well defined and compatible with the quantum 
generalized Verma module relations, and allows to construct infinite quantum jet operator
together with the factorization relation for any equivariant quantum differential operator. Then 
we specialize to the case of $U_{q}(\mathfrak{sl}_{4})$ 
and $\mathcal{O}_{q}(Gr(4,2))$, and we express the corresponding quantum infinite jet 
operator explicitly in terms of $q$-differential operators $\partial_q^{ij}$ for the case 
of $\mathcal O_q(Gr(4,2))$.

Let $V$ be a finite-dimensional left $U_q(\mathfrak p)$-module. 
The coefficient coalgebra $\mathcal{A}_V$ associated to $V$ is defined 
as ${\mathbb C}$-linear span
\[
\mathcal{A}_V =
\big\langle f_{v^*,v} \;\big|\; v\in V,\; v^*\in V^*,\;
f_{v^*,v}(x) =  v^*(x\cdot v),\; x\in U_q(\mathfrak p) \big\rangle .
\]
$\mathcal{A}_V$ is finite-dimensional subspace of 
the Hopf dual $(U_q(\mathfrak p))^\circ$, or
equivalently, it is the image of the right coaction map
\begin{eqnarray}\label{coactionV}
\delta_V^* : V^* \longrightarrow V^* \otimes \mathcal{O}_q(P), 
\qquad v^* \longmapsto \sum v^*_{(0)}\otimes v^*_{(1)}
\end{eqnarray}
so that $\mathcal{A}_V$ is the subcoalgebra of $\mathcal{O}_q(P)$ 
generated by the coefficients $v^*_{(1)}$ in this coaction. 
We also define the right coaction of $\mathcal{O}_{q}(P)$ on $\mathcal{O}_{q}(G)$,
\begin{eqnarray}\label{coactionG}
\Delta_{R} : \mathcal{O}_{q}(G) \longrightarrow \mathcal{O}_{q}(G) \otimes \mathcal{O}_q(P), 
\qquad f \longmapsto \sum_k f_{(0)}^k\otimes\alpha_k.
\end{eqnarray}
with $\alpha_{k}\in \mathcal{A}_{V}$.
We can write 
$\pi_V^q(X)=\sum_r D_r\otimes R_r$ with \(D_r\in \mathcal{W}^q_{\mathcal{O}_{q}(G/P)}(\mathfrak{n}_{-}^*)\), 
\(R_r\in\mathrm{End}(V)\), and subcoalgebra 
\(H\subset U_q(\mathfrak p)\) dual to \(\mathcal A_V\) with dual bases 
\(\{p^\beta\}_\beta\subset H,\{f_\beta\}_\beta\subset\mathcal A_V\) 
fulfilling \(\langle{p^\beta},{f_\gamma}\rangle=\delta^\beta_\gamma\).
Since we assume $V$ to be a finite-dimensional $U_q(\frak{p})$-module, the coalgebras 
$H$ and $\mathcal{A}_V$ are finite-dimensional and $H$ is linear dual of $\mathcal{A}_V$.

In the monoidal category of finite-dimensional coalgebras we have 
coevaluation $\mathrm{coev}(1) \in \mathcal{A}_{V}^* \otimes \mathcal{A}_{V}$, 
which is in terms of dual bases given by 
\[
\mathrm{coev}(1) = \sum_{\beta} p^{\beta} \otimes f_{\beta}
\]
with $\lbrace p^{\beta}\rbrace \subset H$ and $\lbrace f_{\beta} \rbrace \subset \mathcal{A}_{V}$ 
dual bases $\langle p^\beta, f_{\gamma}\rangle= \delta^{\beta}_{\gamma}$. Moreover, the
coevaluation element $\mathrm{coev}(1)$ is independent of the choice of dual bases.
We have a linear map $\Phi: \mathcal{A}_V \rightarrow \mathrm{End}(V)$ given by 
$f_{\beta} \mapsto [\pi^q_V(p)]_{\beta}$, and define the composition 
$(\mathrm{id} \otimes \Phi) (\mathrm{coev}(1))= \sum_{\beta} p^{\beta} \otimes [\pi^q_{V}(p)]_{\beta} \in H\otimes \mathrm{End}(V)$. 
This implies that for $\alpha \in \mathcal{A}_V$,
\[
T_{\alpha}:= (\mathrm{ev}_{\alpha} \otimes \mathrm{id}_V) (\mathrm{id} \otimes \Phi) (\mathrm{coev}(1)),
\]
where $\mathrm{ev}: \mathcal{A}_V \otimes \mathcal{A}_V^* \rightarrow 1$ denotes the evaluation map 
in the same category (we use the notation $\mathrm{ev}_{\alpha}(\cdot):= \mathrm{ev}(\alpha \otimes \cdot)$),
acts as
\begin{eqnarray}\label{T-alpha}
T_\alpha(v):=\sum_\beta p^\beta({\alpha})\ [\pi_V^q(p)]_\beta(v)\in V.
\end{eqnarray}
 \begin{definition}
The \emph{quantum infinite jet operator}
\[
j_q^\infty:\ \mathcal{O}_{q}(G)\square_{\mathcal {O}_{q}(P)} V^* \longrightarrow \mathcal{O}_{q}(G) \square_{\mathcal {O}_{q}(P)}  M(V)^*
\]
is a ${\mathbb C}$-linear map defined by
\begin{equation}\label{eq:jet-def}
\big\langle j_q^\infty(f\otimes v^*),\; X\otimes w\big\rangle
:= \sum_k \langle{a}, {f_{(0)}^k}\rangle\;v^*\big(T_{\alpha_k}(w)\big),\quad X\otimes w\in M(V),
\end{equation}
where $a\in U_q(\frak{n}_{-})$ is the component of $X$ 
associated to its PBW decomposition and
\(\Delta_{R}(f)=\sum_k f_{(0)}^k\otimes\alpha_k\).
\end{definition}
The next observation is a relative version of the standard result on 
the duality pairing between $\mathcal{O}_q(G)$ and $U_q({\mathfrak g})$.
There is a bilinear map
\begin{eqnarray}\label{def:extended pairing}\nonumber
\langle\cdot,\cdot\rangle:
\big(U_q(\mathfrak g)\otimes_{U_q(\mathfrak p)}V\big)
\times
\big(\mathcal{O}_{q}(G)\square_{\mathcal{O}_{q}(P)}V^*\big)
\longrightarrow\mathbb C
\end{eqnarray}
defined by
\begin{equation}\label{eq:extended pair}
\langle X\otimes w,\; f\otimes v^*\rangle
\;:=\;\langle j_q^\infty(f\otimes v^*),\; X\otimes w\rangle,
\end{equation}
where the right hand side relies on the definition of infinite jet operator \eqref{eq:jet-def}.
\begin{lemma}\label{lem:non-deg pair}
The bilinear pairing introduced in \eqref{def:extended pairing} is non-degenerate. 
\end{lemma}
\begin{proof}
Let us assume 
\[
\left\langle
X\otimes w,\,
f\otimes v^*
\right\rangle=0
\]
for all
$X\otimes w\in M(V)
$.
By ~\eqref{eq:extended pair}, this is equivalent to
$
\left\langle
j_q^\infty(f\otimes v^*),\,
X\otimes w
\right\rangle=0
$ for all $X\otimes w \in M(V)$.
We write
\[
\Delta_R(f)=\sum_k f_{(0)}^k\otimes\alpha_k
\]
and apply again the PBW theorem to denote $a\in U_q(\mathfrak n_-)$ 
the component of $X$, the definition of the quantum infinite jet operator 
gives
\begin{eqnarray}
0=
\sum_k
\langle a,f_{(0)}^k\rangle
v^*\!\left(T_{\alpha_k}(w)\right), \quad a\in U_q(\mathfrak n_-), w\in V .
\end{eqnarray}
Since the pairing
$
\langle\cdot,\cdot\rangle:
U_q(\mathfrak g)\times\mathcal O_q(G)
\longrightarrow\mathbb C
$
is non-degenerate, cf. {\cite[§9.4]{klimyk2012quantum}}), its restriction to
\begin{eqnarray}
U_q(\mathfrak n_-)\times\mathcal O_q(N_-)
\longrightarrow\mathbb C
\end{eqnarray}
is non-degenerate, too. This is the pairing determined on generators by,
for example,
$
\langle F_j,u^i_{i+1}\rangle=\delta_{ji}, i,j=1,2, \ldots , rank(\frak{g}),
$
together with the corresponding relations and the Hopf-pairing
identities. We observe that $U_q(\mathfrak n_-)$-component of the pairing
detects the coordinate components $f_{(0)}^k$. Because the canonical pairing
$
V^*\times V\longrightarrow\mathbb C
$
is also non-degenerate, the vanishing of
$
\sum_k
\langle
a,f_{(0)}^k
\rangle
v^*\!\left(T_{\alpha_k}(w)\right)
$
for all $a, w$ implies that all coefficients in
the cotensor expansion vanish. Consequently we have
$
f\otimes v^*=0,
$
which results in the non-degeneracy of the pairing \eqref{eq:extended pair}. 
\end{proof}

Let $V$ be a left $U_q(\mathfrak{p})$-module. We recall that the right 
$\mathcal{O}_q(P)$-coactions on $\mathcal{O}_q(G)\square_{\mathcal{O}_q(P)} V^*$ 
and $\mathcal{O}_q(G)\square_{\mathcal{O}_q(P)} M(V)^*$ are induced by
\eqref{coactionV} and \eqref{coactionG}. By abuse of notation, we denote 
the comodule action on the relative tensor product by $\delta$, 
\begin{eqnarray}\nonumber
& \delta_{V^*}(f\otimes v^*)
=
f_{(0)}\otimes v^*_{(0)}
\otimes f_{(1)}v^*_{(1)},
& \delta_{M(V)^*}(f\otimes\xi)
=
f_{(0)}\otimes\xi_{(0)}
\otimes f_{(1)}\xi_{(1)}
\end{eqnarray}
for $f\otimes v^*\in \mathcal{O}_q(G)\square_{\mathcal{O}_q(P)} V^*$ and 
$f\otimes \xi \in \mathcal{O}_q(G)\square_{\mathcal{O}_q(P)} M(V)^*$.
In what follows we study basic properties of quantum infinite jet operator $j_q^\infty$.
\begin{proposition}\label{prop:jet colinear}
The quantum infinite jet operator $j_q^\infty$ is right $\mathcal{O}_q(P)$-colinear, i.e.
\begin{eqnarray}
\delta_{M(V)^*}\circ j_q^\infty
=(j_q^\infty\otimes
\operatorname{id}_{\mathcal{O}_q(P)})
\circ\delta_{V^*} .
\end{eqnarray}
\end{proposition}

\begin{proof}
Assume $f\otimes v^*\in\mathcal{O}_q(G)\square_{\mathcal{O}_q(P)}V^*$ and
$X\otimes w\in M(V)$. By definition of $\mathcal{O}_q(P)$-coaction 
on $M(V)^*$,
\begin{eqnarray}
\begin{aligned}
\left\langle
\delta_{M(V)^*}
\bigl(j_q^\infty(f\otimes v^*)\bigr),
X\otimes w\otimes p
\right\rangle & = \,
\left\langle
j_q^\infty(f\otimes v^*),
\, \, X\otimes p\cdot w
\right\rangle \nonumber \\
& = \,
\left\langle
X\otimes p\cdot w,
\,\, f\otimes v^*
\right\rangle.
\end{aligned}
\end{eqnarray}
The diagonal coaction and the pairing ~\eqref{eq:extended pair} imply
\begin{eqnarray} \nonumber
\begin{aligned}
\langle
(j_q^\infty\otimes\operatorname{id}_{\mathcal{O}_q(P)})
\delta_{V^*}(f\otimes v^*),
X\otimes w\otimes p
\rangle 
& = \,
\langle
j_q^\infty(f_{(0)}\otimes v^*_{(0)}),
X\otimes w
\rangle
\langle
f_{(1)}v^*_{(1)},p
\rangle
\nonumber \\
& = \,
\langle
X\otimes w,
f_{(0)}\otimes v^*_{(0)}
\rangle
\langle
f_{(1)}v^*_{(1)},p
\rangle,
\end{aligned}
\end{eqnarray}
and so it remains to verify
\begin{eqnarray}
\langle
X\otimes w,
f_{(0)}\otimes v^*_{(0)}
\rangle
\langle
f_{(1)}v^*_{(1)},p
\rangle =
\langle
X\otimes(p\cdot w),
f\otimes v^*
\rangle.
\end{eqnarray}
We notice that this identity is exactly the required covariance property of the pairing,
 \begin{eqnarray} \label{p-covariancepairing}
\begin{aligned}
\langle
X\otimes w,
f_{(0)}\otimes v^*_{(0)}
\rangle
\langle
f_{(1)}v^*_{(1)},p
\rangle & =
\langle
X\otimes w,
f_{(0)}\otimes v^*_{(0)}
\rangle
\langle
f_{(1)},p_{(1)}
\rangle
\langle
v^*_{(1)},p_{(2)}
\rangle
\\ 
 & = 
\langle
X\otimes w,
f_{(0)}\otimes
\bigl(v^*_{(0)}
\langle
v^*_{(1)},p_{(2)}
\rangle\bigr)
\rangle
\langle
f_{(1)},p_{(1)}
\rangle .
\end{aligned}
\end{eqnarray}
By the duality between the right $\mathcal{O}_q(P)$-coaction on
$V^*$ and the left $U_q(\mathfrak p)$-action on $V$, we have
$
p\triangleright v^*
=
v^*_{(0)}
\langle v^*_{(1)},p\rangle$ for $p\in U_q(\mathfrak p)$.
Substituting $p=p_{(2)}$, \eqref{p-covariancepairing} equals to
$
\langle
X\otimes w,
f_{(0)}\otimes
(p_{(2)}\triangleright v^*)
\rangle
\langle
f_{(1)},p_{(1)}
\rangle .
$
Then the compatibility of the pairing and
$U_q(\mathfrak p)$-action on the quantum
generalized Verma module $M(V)$ reduces 
\eqref{p-covariancepairing} further to
\[
\begin{aligned}
\langle
Xp_{(2)}\otimes w,
f_{(0)}\otimes v^*
\rangle
\langle
f_{(1)},p_{(1)}
\rangle
=
\langle
X\otimes w,
f_{(0)}\otimes v^*_{(0)}
\rangle
\langle
f_{(1)}v^*_{(1)},p
\rangle .
\end{aligned}
\]
Because this equals 
$
\langle
X\otimes p\cdot w,
f\otimes v^*
\rangle ,
$
we arrive at the required identity
\[
\delta_{M(V)^*}\circ j_q^\infty
=(j_q^\infty\otimes
\operatorname{id}_{\mathcal{O}_q(P)})
\circ\delta_{V^*} .
\]
\end{proof}
The cotensor product 
$\mathcal{O}_q(G)\square_{\mathcal{O}_q(P)}V^*$ 
can be equipped with the left $U_q(\frak{g})$-action 
induced by the right coregular action on $\mathcal{O}_q(G)$,
\[
X\triangleright(f\otimes v^*)
=
(X\triangleright f)\otimes v^*,
\qquad
X\triangleright f 
=
\left\langle f_{(1)},X\right\rangle f_{(2)}
\]
for $X\in U_q(\frak{g})$ and $f\otimes v^* \in \mathcal{O}_q(G)\square_{\mathcal{O}_q(P)}V^*$.
\begin{lemma} \label{lem:jetUq(g)equivariance}
The quantum infinite jet operator $j_q^\infty$ is $U_q(\mathfrak g)$-equivariant, i.e.
\begin{eqnarray}\label{uqg-jet}
j_q^\infty \circ X\triangleright
=
X\triangleright \circ j_q^\infty
\end{eqnarray}
for all $X\in U_q(\mathfrak g)$.
\end{lemma}
\begin{proof}
In the light of Lemma~\ref{lem:non-deg pair}, it is sufficient to verify 
our equality after the evaluation on an arbitrary element $Y\otimes w\in M(V)$ 
since the pairing \eqref{eq:extended pair} is non-degenerate. Therefore, we
have for $f\otimes v^*\in\mathcal{O}_q(G)\square_{\mathcal{O}_q(P)}V^*$
$$
\begin{aligned}
\langle
j_q^\infty(X\triangleright(f\otimes v^*)),
Y\otimes w
\rangle
&=
\langle
Y\otimes w,
(X\triangleright f)\otimes v^*
\rangle .
\end{aligned}
$$
By co-regularity of the action
$
X\triangleright f
=
\langle f_{(1)},X\rangle f_{(2)}
$
and the Hopf-pairing identity
$
\langle f,XY\rangle
=
\langle f_{(1)},X\rangle
\langle f_{(2)},Y\rangle ,
$
we obtain
\[
\begin{aligned}
\langle
j_q^\infty(X\triangleright(f\otimes v^*)),
Y\otimes w
\rangle
&=
\langle
XY\otimes w,
f\otimes v^*
\rangle .
\end{aligned}
\]

On the other hand, $U_q(\mathfrak g)$ action 
$
X\triangleright
j_q^\infty(f\otimes v^*)
$
is characterized by
\begin{eqnarray}
\begin{aligned} \nonumber
\langle
X\triangleright j_q^\infty(f\otimes v^*),
Y\otimes w
\rangle
=
\langle
j_q^\infty(f\otimes v^*),
XY\otimes w
\rangle
=
\langle
XY\otimes w,
f\otimes v^*
\rangle ,
\end{aligned}
\end{eqnarray}
so that the comparison gives
\begin{eqnarray} \nonumber
\langle
j_q^\infty(X\triangleright(f\otimes v^*)),
Y\otimes w
\rangle
=
\langle
X\triangleright j_q^\infty(f\otimes v^*),
Y\otimes w
\rangle
\end{eqnarray}
for all $Y\otimes w \in M(V)$. By non-degeneracy of the
pairing \eqref{uqg-jet} follows and so $j_q^\infty$ is 
$U_q(\mathfrak g)$-equivariant.
\end{proof}
\begin{proposition}\label{prop:jet-intertwiner}
Let $V,W$ be finite-dimensional $U_q(\mathfrak p)$-modules and 
\begin{eqnarray}
\varphi:M(V^*)\longrightarrow M(W^*)
\end{eqnarray}
a $U_q(\mathfrak g)$-module homomorphism between quantum generalized
Verma modules. Then there exists a $U_q(\mathfrak g)$-equivariant quantum 
differential operator
\begin{eqnarray}
D_\varphi:
\mathcal{O}_q(G)\square_{\mathcal{O}_q(P)}W
\longrightarrow
\mathcal{O}_q(G)\square_{\mathcal{O}_q(P)}V
\end{eqnarray}
fulfilling
\begin{eqnarray}
j_q^\infty\circ D_\varphi
=
(\operatorname{id}_{\mathcal{O}_q(G)}
\otimes\varphi^*)\circ j_q^\infty.
\end{eqnarray}
\end{proposition}
\begin{proof}
Assume that $\varphi:M(V^*)\longrightarrow M(W^*)$ is $U_q(\mathfrak g)$-equivariant map. 
By the $\mathcal{O}_q(P)$-colinearity of $j^{\infty}_q$, cf. Proposition~\ref{prop:jet colinear}, and 
the compatibility of $\varphi^*$ with the corresponding right $\mathcal{O}_q(P)$-coactions, we have a 
well-defined map
$$
\operatorname{id}_{\mathcal{O}_q(G)}\otimes\varphi^*
:
\mathcal{O}_q(G)\square_{\mathcal{O}_q(P)}M(W^*)^*
\longrightarrow
\mathcal{O}_q(G)\square_{\mathcal{O}_q(P)}M(V^*)^* .
$$
We define $D_\varphi$ by the equality
$$
j_q^\infty(D_\varphi(s))
=
(\operatorname{id}_{\mathcal{O}_q(G)}\otimes\varphi^*)
j_q^\infty(s), \quad s\in\mathcal{O}_q(G)\square_{\mathcal{O}_q(P)}W.
$$
Since $j_q^\infty$ is $U_q(\mathfrak g)$-equivariant, cf. Lemma~\ref{lem:jetUq(g)equivariance}, 
and $\varphi^*$ is $U_q(\mathfrak g)$-equivariant, we obtain for every $X\in U_q(\mathfrak g)$
$$
\begin{aligned}
j_q^\infty\bigl(D_\varphi(X\triangleright s)\bigr)
&=
(\operatorname{id}\otimes\varphi^*)
j_q^\infty(X\triangleright s)
=
(\operatorname{id}\otimes\varphi^*)
\bigl(X\triangleright j_q^\infty(s)\bigr)
\\
&=
X\triangleright
(\operatorname{id}\otimes\varphi^*)j_q^\infty(s)
=
X\triangleright j_q^\infty(D_\varphi(s))
\\
&=
j_q^\infty(X\triangleright D_\varphi(s)).
\end{aligned}
$$
Due to non-degeneracy of the pairing, cf. Lemma~\ref{lem:non-deg pair}, we get
$$
D_\varphi \circ X\triangleright 
=
X\triangleright\, \circ\, D_\varphi
$$
and so $D_\varphi$ is $U_q(\mathfrak g)$-equivariant.
\end{proof}


We shall now specialize again to the case $\mathfrak{g}= \mathfrak{sl}_4$ and 
quantum generalized flag manifold $\mathcal{O}_q(Gr(4,2))$. The elements 
$\mathcal{O}^n_{\det}, n\in{\mathbb N}$, studied in Theorem~\ref{prop:hom-verma-n}, 
provide representation theoretical description of $\mathfrak{sl}_4$-intertwinning 
maps, which we are now going to convert into quantum differential operators. 

Let \(f\otimes w\in \mathcal{O}_{q}(SL_{4})\square_{\mathcal O_q(P)}W\), and
\(X\otimes w'\in M(W^*)\) such that $X$ has a component \(a\in U_q(\mathfrak n_-)\)
with respect to its PBW decomposition. Assuming  
\(\pi_{W^*}^q(X)=\sum_r D_r\otimes R_r\in\mathcal{W}^{q}_{\mathcal{O}_{q}(Gr(4,2))}(\mathfrak{n}^*_{-})\otimes\mathrm{End}(W^*)\),
see \eqref{def:extended pairing}, we have
\begin{equation}\label{eq:WeylJet}
\big\langle j_q^\infty(f\otimes w),\; X\otimes w'\big\rangle
= \sum_{k,r}\; \varepsilon\!\big(D_r(f^{k}_{(0)})\big)\; w\!\big( R_{r} \circ T_{\alpha_k}(w')\big),
\end{equation}
with \(\varepsilon\) the counit on \(\mathbb{C}_{q}[{\mathfrak n_-^*}]\) and 
$\{T_{\alpha_k}\}$ defined in~\eqref{T-alpha}.
Since \(\pi_{W^*}^q(X)=\sum_r D_r\otimes R_r\),
the quantum Weyl algebra part components \(D_r\) correspond to the left multiplication
operators \(L_{a_r}\) on \(U_q(\mathfrak n_-)\) under the PBW isomorphism \(\phi_q\).
Hence, for any \(y\in\mathbb C_q[\mathfrak n_-^*]\) and arbitrary value of the index $r$,
\[
\langle a,\,y\rangle
= \varepsilon\!\big((\phi_q\circ L_{a_r}\circ\phi_q^{-1})(y)\big)
= \varepsilon\!\big(D_r(y)\big)
\]
since \(\phi_q\circ L_{a_r}\circ\phi_q^{-1}= D_r\)
as operators on \(\mathbb C_q[\mathfrak n_-^*]\), and $R_{r}$ acts by endomorphisms of $V$.
The substitution into left hand side of \eqref{eq:WeylJet} then gives 
\[
\langle j_q^\infty(f\otimes w),\,X\otimes w'\rangle
= \sum_{k,r}\varepsilon\,\!\big(D_r(f_{(0)}^k)\big)\;
w\,\!\big(R_{r} \circ T_{\alpha_k}(w')\big).
\]
\begin{proposition}\label{lem:det}
Let us assume $f\otimes w\in\mathcal O_q(SL(4))\square_{\mathcal O_q(P)}W$, $w'\in W^*$, $n\in{\mathbb N}$. Then
\[
\big\langle j_q^\infty(f\otimes w),\;\mathcal O^n_{\det}\otimes w'\big\rangle
= \sum_k \varepsilon\,\!\bigl((2x_{11}x_{22} - (q+q^{-1}) x_{12}x_{21})^n(f^{k}_{(0)})\bigr)\;w\,\!\bigl(T_{\alpha_k}(w')\bigr).
\]
By Theorem~\ref{prop:hom-verma-n}, there are induced $U_q(\frak{sl}_4)$-equivariant quantum differential operators 
$\mathcal{D}^n_{\det}$ associated to the homomorphisms between quantum generalized Verma modules determined by 
elements $\mathcal{O}^n_{\det}$:
\begin{equation}
\mathcal{D}^n_{\det}
=
(2\partial_q^{11}\partial_q^{22}-(q+q^{-1})\partial_q^{12}\partial_q^{21})^n: 
\mathbb{C}_{q}[{\mathfrak n_-^*}]\otimes\mathbb{C}_{2-n} \longrightarrow  
\mathbb{C}_{q}[{\mathfrak n_-^*}]\otimes\mathbb{C}_{3n+2} .
\end{equation}
They fulfill the $U_q(\frak{sl}_4)$-intertwining properties
\begin{eqnarray}
\mathcal{D}^n_{\det} \circ \pi_{\mathbb{C}_{2-n}}^q(X) 
= \pi_{\mathbb{C}_{3n+2}}^q(X) \circ \mathcal{D}^n_{\det}\quad \mbox{for all} \quad X\in U_q(\frak{sl}_4).
\end{eqnarray} 
\end{proposition}
\begin{proof}
Let $n\in{\mathbb N}$.
By \eqref{eq:WeylJet}, we have $\pi_{W^*}^q(X)=\sum_r D_r\otimes R_r$ for any 
$X\in U_q(\mathfrak{sl}_4)$. 
We denote by $\mathcal{D}^n_{\det}$ the $U_q(\frak{sl}_4)$-equivariant quantum 
differential operator associated to the $U_q(\frak{sl}_4)$-homomorphism $\varphi_n$
acting between the quantum generalized Verma module and determined by element 
$\mathcal{O}^n_{\det}$,
cf. Theorem~\ref{prop:hom-verma-n}. Therefore, by Proposition~\ref{prop:jet-intertwiner}, 
$
j_q^\infty\circ \mathcal{D}^n_{\det}
=
(\operatorname{id}
\otimes \varphi_n^*)\circ j_q^\infty$,
which implies
\[
\begin{aligned}
\big\langle j_q^\infty
\circ \mathcal{D}^n_{\det}(f\otimes w),
1\otimes v'\big\rangle
=
\big\langle (\operatorname{id}
\otimes \varphi_n^*)\circ j_q^\infty(f\otimes w),
(1\otimes v')\big\rangle.
\end{aligned}
\]
where $v'\in V^*$. Since $\varphi_n(1\otimes v')=\mathcal O^{n}_{\det}\otimes w'$, we have
\[
\begin{aligned}
\big\langle j_q^\infty
\circ \mathcal{D}^n_{\det}(f\otimes w),
1\otimes v'\big\rangle
= \big\langle j_q^\infty(f\otimes w),
\varphi_n(1\otimes v')\big\rangle
=
\big\langle j_q^\infty(f\otimes w),
\mathcal O^{n}_{\det}\otimes w'\big\rangle.
\end{aligned}
\]
Then by the Proposition~\ref{lem:det},
\begin{equation}\label{eq:D-det equation}\nonumber
\begin{aligned}
\big\langle j_q^\infty
\circ \mathcal{D}^n_{\det}(f\otimes w),
1\otimes v'\big\rangle =
\sum_k
\varepsilon\!\left(
\bigl(2x_{11}x_{22}
-(q+q^{-1})x_{12}x_{21}\bigr)^n
(f_{(0)}^k)
\right)
w\!\left(T_{\alpha_k}(w')\right).
\end{aligned}
\end{equation}
The identity between the coordinate operators \(x_{ij}\) and the quantum differential operators 
\(\partial_q^{ij}\), \eqref{quantumFourier}, allows to obtain the required quantum differential operators
\begin{equation}
\mathcal{D}^n_{\det}
=
\bigl(2\partial_q^{11}\partial_q^{22}
-(q+q^{-1})\partial_q^{12}\partial_q^{21}\bigr)^n.
\end{equation}
Their source and target domains as well as equivariance properties follow from 
the explicit formulas presented in Theorem~\ref{prop:hom-verma-n}.
\end{proof}
\section{Open problems}

We briefly mention several immediate questions related to the present development.
The natural generalization of our results to $Gr(2n,n)$ leads to 
\begin{conjecture}\label{conjecture}
         In general, for $\mathcal{O}_{q}(Gr(2n,n))$, $q$-deformation of determinant of $n\times n$-matrix
				$(\theta_{ij})_{n\times n}$ given by $$\mathcal{O}_{\det}:= \sum_{\rho, \sigma \in S_{n}} (-q)^{sgn (\rho)l(\sigma)}\theta_{\rho(1)
				(\sigma\circ \rho)(1)}\theta_{\rho(2)(\sigma\circ \rho)(2)}....\theta_{\rho(n)(\sigma\circ \rho)(n)}$$ 
				generates $U_{q}(\mathfrak{sl}_{2n})$-equivariant homomorphisms between 
				quantum generalized Verma modules $M(\lambda^{'})$ and $M(\lambda^{'}+ 4n)$ for 
				some unique $\lambda^{'}\in \mathfrak{h}^{*}$ and $q\in \mathbb{C}\setminus \lbrace 0,1 \rbrace$.
\end{conjecture}
Another question is related to the origin of singular vectors in our
particular example and its generalization to arbitrary rank $n$.
Denoting the coordinate functions on the space of $n\times n$-matrices
by $x_{ij}, i,j=1,\ldots ,n$, the set of second order differential 
operators ($\partial_{cd}$ is the shorthand notation for $\frac{\partial}{\partial{x_{cd}}}$)
\begin{eqnarray}
\sum\limits_{a=1}^n\sum\limits_{b=1}^n x_{ab}\partial_{ai}\partial_{jb} -(k-n)\partial_{ji}, \quad\quad i,j=1,\ldots ,n
\end{eqnarray}
annihilates the polynomial function $\mathrm{det}^k(x_{ij})$. These operators 
represent the action of Fourier transformed generators of positive 
nilradical in ${\mathfrak sl}_{2n}$ given by square $n\times n$-matrices. What is the
$q$-analogue of this classical system of second order operators whose
solution space are the powers of quantum determinant?

Although we described the quantum linear Grassmanian in terms of $U_q(\frak{sl}_4)$
and its parabolic subalgebra, the isomorphism $U_q(\frak{sl}_4)\simeq U_q(\frak{so}_6)$
gives alternative realization of our geometry in the framework of four dimensional 
quantum conformal geometry.
Therefore, our quantum differential invariants given by powers of quantum $q$-determinants
correspond to a class of quantum $q$-differential invariants for $U_q(\frak{so}_6)$. It is 
natural to conjecture they are the quantum analogues of well-known and studied Paneitz operators.



\bigskip

\noindent
\textsc{Arnab Bhattacharjee}\\
Mathematical Institute\\
Charles University\\
Prague, Czech Republic\\
\textit{E-mail address:} \texttt{bhattacharjeea@karlin.mff.cuni.cz}

\bigskip

\noindent
\textsc{Petr Somberg}\\
Mathematical Institute\\
Charles University\\
Prague, Czech Republic\\
\textit{E-mail address:} \texttt{somberg@karlin.mff.cuni.cz}
\end{document}